\documentclass[11pt,reqno]{amsart}
\usepackage[a4paper,margin=1.1in]{geometry}
\usepackage{amsmath,amssymb,amsthm,mathtools}
\usepackage[shortlabels]{enumitem}
\usepackage{booktabs}
\usepackage{tikz}
\usepackage[hidelinks,allcolors=black,allbordercolors=black,pdfhighlight=/N]{hyperref}

\numberwithin{equation}{section}
\newtheorem{theorem}{Theorem}[section]
\newtheorem{proposition}[theorem]{Proposition}
\newtheorem{lemma}[theorem]{Lemma}

\newtheorem{mainthm}{Theorem}

\newtheorem{maincor}[mainthm]{Corollary}
\newtheorem*{conj16}{Conjecture 1.6 of \cite{AMP23}}
\newtheorem*{conj104}{Conjecture 10.4 of \cite{AMP23}}
\theoremstyle{definition}

\theoremstyle{remark}
\newtheorem{remark}[theorem]{Remark}

\newcommand{\C}{\mathbb C}
\newcommand{\Z}{\mathbb Z}
\newcommand{\g}{\mathfrak g}
\newcommand{\gn}{\mathfrak g^{\natural}}
\newcommand{\gl}{\mathfrak{gl}}
\newcommand{\sli}{\mathfrak{sl}}
\newcommand{\W}{\mathcal W}
\newcommand{\Hc}{\mathcal H}
\newcommand{\Mh}{\mathcal M}
\newcommand{\Ex}{\mathcal E}
\newcommand{\Cc}{\mathcal C}
\newcommand{\Ac}{\mathcal A}
\newcommand{\cD}{\mathcal D}
\newcommand{\vac}{|0\rangle}
\newcommand{\no}[1]{{:}#1{:}}
\newcommand{\Etr}{E^{\mathrm{tr}}}
\newcommand{\one}{\mathbf 1}
\newcommand{\sug}{\mathrm{sug}}
\newcommand{\Sug}{\mathrm{Sug}}
\newcommand{\bL}{\bar L}
\newcommand{\tG}{\widetilde G}
\DeclareMathOperator{\tr}{tr}
\DeclareMathOperator{\ad}{ad}
\DeclareMathOperator{\Hom}{Hom}

\begin{document}

\title[Conjectures on collapsing levels]{On some conjectures about collapsing levels\\ of hook-type and rectangular $\W$-algebras}

\author{Dra\v{z}en Adamovi\'c}
\address{D.A.: Department of Mathematics, Faculty of Science, University of Zagreb, Bijeni\v{c}ka 30, 10\,000 Zagreb, Croatia}
\email{adamovic@math.hr}

\author{Pierluigi M\"oseneder Frajria}
\address{P.MF.: Politecnico di Milano, Polo regionale di Como, Via Anzani 42, 22100 Como, Italy}
\email{pierluigi.moseneder@polimi.it}

\author{Paolo Papi}
\address{P.P.: Dipartimento di Matematica, Sapienza Universit\`a di Roma, P.le A. Moro 2, 00185 Roma, Italy}
\email{papi@mat.uniroma1.it}

\begin{abstract}
We prove two conjectures, stated in our previous work, on collapsing levels of $\W$-algebras of type $A$. For the hook-type $\W$-algebras $\W_k(\sli_{m+n},f_{m,n})$ with $n\ge2$ we show that the conformal level $k=-\frac{m(m+n)}{m+1}$ is never collapsing. For the rectangular $\W$-algebras $\W_k(\sli_{2q},f_{[2,q]})$ we show that the conformal level $k=-2q+2-\frac1q$ is not collapsing, and that the simple $\W$-algebra at this level is isomorphic to $\W_{-5/2}(\sli_4,f_{[2,2]})$ for every $q\ge2$. When $n-1$ divides $m+1$, we also decompose $\W_k(\sli_{m+n},f_{m,n})$ at $k=-\frac{m(m+n)}{m+1}$ as a module over its affine vertex subalgebra.
\end{abstract}

\maketitle

\section{Introduction}

Let $\g$ be a simple Lie algebra, $f\in\g$ a nilpotent element and $k\in\C$ a non-critical level. We denote by $\W^k(\g,f)$ the universal affine $\W$-algebra \cite{KRW,KW} and by $\W_k(\g,f)$ its unique simple quotient. Let $\gn$ be the centraliser in $\g$ of an $\sli_2$-triple containing $f$. The universal $\W$-algebra contains a homomorphic image of a universal affine vertex algebra $V^{\beta_k}(\gn)$, generated by the fields $J^{\{a\}}$, $a\in\gn$ \cite{KW}. Let $\mathcal V_k(\gn)$ be its image in $\W_k(\g,f)$. Following \cite{AKMPP18,AMP23}, the level $k$ is called \emph{conformal} if the Sugawara vector of $\mathcal V_k(\gn)$ coincides with the conformal vector of $\W_k(\g,f)$, and \emph{collapsing} if $\W_k(\g,f)=\mathcal V_k(\gn)$. 

For minimal nilpotent elements the collapsing levels were determined in \cite{AKMPP18}. In \cite{AMP23} we developed new methods, also valid at non-admissible levels, and applied them to hook-type and rectangular nilpotent elements of $\sli_N$: we determined all conformal levels and, in most cases, whether they are collapsing. The two remaining families of conjectural cases concern conformal levels predicted to be non-collapsing. 
We complete the analysis of \cite{AMP23} by proving both conjectures, strengthening several results of that paper and deriving their consequences. The main results are Theorems \ref{thm:C}, \ref{thm:E} and \ref{thm:F}. The methods used are described later in Subsection \ref{strat}.

\subsection{Hook-type \texorpdfstring{$\W$}{W}-algebras}
Let $m\ge 1$, $n\ge 1$, $N=m+n$, $k\in\C\setminus\{-N\}$, and put
\[
\psi:=k+N=k+h^\vee,\qquad \alpha:=\psi-1 .
\]
Let $f=f_{m,n}\in\sli_N$ be a nilpotent element of Jordan type $(m,1^n)$, let $\W^k=\W^k(\sli_N,f)$, let $M\subset\W^k$ be its maximal ideal and $\W_k=\W^k/M$. For $m>1$ we have $\gn\cong\gl_n$. For $m=1$ we use $\gn$ for the block subalgebra $\{\operatorname{diag}(A,-\tr A):A\in\gl_n\}\subset\sli_{n+1}$. We let $\varpi$ span its centre and write $\mathcal V(\gn)$ for $\mathcal V_k(\gn)$.
By \cite[Thm.~5.2]{AMP23}, the embedding $\mathcal V(\gn)\hookrightarrow\W_k$ is conformal exactly at the levels
\begin{gather*}
k^{(1)}_{m,n}=-\tfrac{m}{m+1}h^\vee\ (n>1),\qquad k^{(2)}_{m,n}=-\tfrac{(m-1)h^\vee-1}{m},\\
k^{(3)}_{m,n}=-\tfrac{(m-2)h^\vee+1}{m-1}\ (m>1),\qquad k^{(4)}_{m,n}=-\tfrac{(m-1)h^\vee}{m}.
\end{gather*}
The levels $k^{(4)}_{m,n}$ and, for $n\ne m-1$, $k^{(3)}_{m,n}$ are collapsing \cite[Thm.~6.2]{AMP23}, while the admissible levels among $k^{(1)}_{m,n}$ and $k^{(2)}_{m,n}$ are not \cite[Thm.~9.6]{AMP23}.

\begin{conj16}
The level $k=k^{(1)}_{m,n}$ is always non-collapsing.
\end{conj16}

As a vertex algebra, $\W^k$ does not depend on the choice of a good grading for $f$ {\cite[\S3.2.5]{AKM}}. We shall work with the \emph{even} good grading of Section~\ref{sec:hook}, which is the natural one for the Miura map.
Besides the fields $J^{\{a\}}$ ($a\in\gn$), the Virasoro field and fields of weight $3,\dots,m$ on which $\gn$ acts trivially, $\W^k$ is strongly generated by two families of fields $G^+_a$ and $G^-_b$, $1\le a,b\le n$ \cite[Thm.~5.1]{AMP23}. They span $\gn$-modules isomorphic to $\C^n$ and $(\C^n)^*$, and $J^{\{\varpi\}}_{(0)}$ acts on them by $\pm\frac{m+n}{m}$. Put $H=\frac{m}{m+n}J^{\{\varpi\}}$. Then $H_{(0)}G^\pm_a=\pm G^\pm_a$. We use the version of these fields adapted to the even good grading (see Lemma~\ref{lem:gens}). Their conformal weights are then $1$ (for $G^+_a$) and $m$ (for $G^-_b$), so that $(G^+_a)_{(m)}G^-_b$ has weight $0$, and $\gl_n$-invariance gives
\begin{equation}\label{eq:lambda}
(G^+_a)_{(m)}G^-_b=\lambda_{m,n}(k)\,\delta_{ab}\,\vac
\end{equation}
for a scalar $\lambda_{m,n}(k)$, well defined up to a non-zero factor (the normalisation of $G^\pm$).
Put
\[
Z_{m,n}:=\Bigl\{\tfrac{n+j}{j}\;:\;1\le j\le m\Bigr\}.
\]

\begin{mainthm}\label{thm:A}
Let $k\neq -N$. In the Miura realisation of Section~\ref{sec:hook} one has, up to non-zero scalars,
\begin{gather}
G^+_a\ \mapsto\ E_{a*},\notag\\
G^-_b\ \mapsto\ P^{(m)}_b:=\no{\bigl(\alpha\partial-h_m+E\cdot\bigr)\bigl(\alpha\partial-h_{m-1}+E\cdot\bigr)\cdots\bigl(\alpha\partial-h_2+E\cdot\bigr)E_{*b}}\label{eq:explicitG}
\end{gather}
(see \eqref{eq:Pdef} for the precise meaning). With this normalisation,
\[
\lambda_{m,n}(k)=\prod_{j=1}^{m}\bigl(j(\psi-1)-n\bigr).
\]
In particular $\lambda_{m,n}(k)=0$ if and only if $\psi\in Z_{m,n}$.
\end{mainthm}

\begin{mainthm}\label{thm:B}
Let $m\ge1$ and $n\ge 2$. The conformal level $k^{(1)}_{m,n}=-\frac{m}{m+1}h^\vee$ is not collapsing. Hence Conjecture~1.6 of \cite{AMP23} holds.
\end{mainthm}

Indeed, at $k=k^{(1)}_{m,n}$ every factor $j(\psi-1)-n$ of $\lambda_{m,n}(k)$ is negative (see the proof of Theorem~\ref{thm:B}).

\begin{mainthm}\label{thm:C}
Let $k\neq -N$ and let $\W^k[\neq0]$ be the sum of the eigenspaces of $H_{(0)}$ with nonzero eigenvalue. The following are equivalent:
\begin{enumerate}[(a)]
\item $G^+_a\in M$ or $G^-_a\in M$ for some $a$;
\item $\W^k[\neq 0]\subset M$;
\item $\lambda_{m,n}(k)=0$;
\item $\psi\in Z_{m,n}$.
\end{enumerate}
If $k$ is one of the conformal levels $k^{(1)}_{m,n},\dots,k^{(4)}_{m,n}$, these conditions are also equivalent to
\begin{enumerate}[(a)]\setcounter{enumi}{4}
\item $k$ is collapsing.
\end{enumerate}
\end{mainthm}

\begin{maincor}\label{cor:D}
Let $m,n\ge1$.
\begin{enumerate}[(1)]
\item The conformal level $k^{(2)}_{m,n}=-\frac{(m-1)h^\vee-1}{m}$ is collapsing if and only if $(n+1)\mid m$.
\item For $m\ge2$ the conformal level $k^{(3)}_{m,n}$ is collapsing for every $n\ge1$. 
\end{enumerate}
\end{maincor}
\begin{remark} Note that (2) includes the case $n=m-1$, which is not covered by \cite[Thm.~6.2]{AMP23}; in that case $k^{(3)}_{m,m-1}=k^{(2)}_{m,m-1}$.
\par {Let $n\ge2$. At $k^{(1)}_{m,n}$, Theorem~\ref{thm:B} removes the non-collapsing hypothesis from \cite[Thm.~8.2]{AMP23}. At $k^{(2)}_{m,n}$, if $m/(n+1)\notin\Z$, part~(1) of Corollary~\ref{cor:D} and the argument of \cite[Lemma~8.1 and Thm.~8.2]{AMP23} show that every $H_{(0)}$-eigenspace of $\W_k$ is an irreducible $\mathcal V_k(\gn)$-module. The highest weight of its affine factor can depend periodically on the eigenvalue of $H_{(0)}$. For instance, when $m=n=2$ and $k=k^{(2)}_{2,2}=-3/2$, the affine factor of the eigenspace with eigenvalue two is the vacuum module $L_{-1/2}(\sli_2)$ \cite[Thm.~8.1 and (8.3)]{AKMPP2}.}
\end{remark}
\begin{remark}\label{rem:consistency}
Theorem~\ref{thm:A} specialises as follows in the cases that were already known; here $\doteq$ denotes equality up to a non-zero factor.
\begin{enumerate}[(i)]
\item For $n=1$ (subregular $\W$-algebras, $N=m+1$), Theorem~\ref{thm:A} reads $\lambda\doteq\prod_{j=1}^{N-1}\bigl(j(k+N-1)-1\bigr)$. This is the Feigin--Semikhatov coefficient of the leading pole of $E(z)F(w)$ in $W^{(2)}_N$ \cite{FS}; for $N=3$ (Bershadsky--Polyakov) it is $(k+1)(2k+3)$. Formula \eqref{eq:explicitG} is the hook-type analogue of the Feigin--Semikhatov realisation.
\item For $m=2$ (minimal $\W$-algebras of $\sli_{n+2}$), $\lambda\doteq(k+1)(2k+h^\vee)$, i.e.\ the polynomial $p(k)$ of \cite{AKMPP18} whose zeros are the collapsing levels.
\item For $m=1$, $\W^k=V^k(\sli_{n+1})$ and $\lambda\doteq k$.
\item {At the zero $\psi=n+1$, for $m\ge3$, the simple quotient is isomorphic to the tensor product of a rank-one Heisenberg vertex algebra and the simple principal $\W$-algebra of $\sli_{m-1}$ at level $-(m-1)+(n+1)$ by \cite[Thm.~5.9]{CFLN}.}
\end{enumerate}
\end{remark}

\subsection{Rectangular \texorpdfstring{$\W$}{W}-algebras}
For $m,q\ge2$ let $f_{[m,q]}\in\sli_{mq}$ be a nilpotent element with $m$ Jordan blocks of size $q$, so that $\gn\cong\sli_m$. In \cite[\S10]{AMP23} we showed that the conformal levels are
\[
k^{[1]}_{m,q}=-\tfrac{mq^2}{q+1},\qquad k^{[2]}_{m,q}=-\tfrac{mq^2-mq+1}{q},\qquad k^{[3]}_{m,q}=-\tfrac{mq^2-mq-1}{q},
\]
and that they are all collapsing, except possibly $k^{[2]}_{2,q}$ \cite[Thm.~10.2]{AMP23}. For $m=2$ the argument of \cite{AMP23} breaks down, because the generators of conformal weight two span a copy of the adjoint representation of $\gn=\sli_2$, whose Sugawara conformal weight at level $-1$ is also two. For $q=2$ we have $k^{[2]}_{2,2}=-\frac52$, and {Adamovi\'c, Milas and Penn identified $\W_{-5/2}(\sli_4,f_{[2,2]})$ with $\operatorname{Com}(\Hc,\mathcal S(2))$, where $\mathcal S(2)$ is the rank-two Weyl vertex algebra and $\Hc$ is its diagonal rank-one Heisenberg vertex subalgebra \cite[Thm.~4.2]{AMPe}.} In particular this level is not collapsing.

{Arakawa, van Ekeren and Moreau asked whether the simple rectangular $\W$-algebra at level $-mq+(mq-1)/q$ is $L_{-1}(\sli_m)$ \cite[Remark~8.10]{AEM}. For $m\ge3$ this is \cite[Thm.~10.2]{AMP23}. For $m=2$ we proposed the following description in \cite{AMP23}.}

\begin{conj104}
For $q\ge2$, the level $k^{[2]}_{2,q}$ is not collapsing, and
\[
\W_{k^{[2]}_{2,q}}(\sli_{2q},f_{[2,q]})\cong\W_{-5/2}(\sli_4,f_{[2,2]}).
\]
\end{conj104}

In Section~\ref{sec:rect} we introduce, for $\xi\in\sli_2$, the generators $J^\xi$ and $G^\xi$ of conformal weights one and two, respectively (see \eqref{eq:r-gens}), which span copies of the adjoint representation, and we put $\tG^\xi=\frac{q}{q-1}G^\xi$.

\begin{mainthm}\label{thm:E}
Let $q\ge2$ and $k_q:=k^{[2]}_{2,q}=-2q+2-\frac1q$. The following statements establish Conjecture~10.4 of \cite{AMP23}.
\begin{enumerate}[(1)]
\item The level $k_q$ is not collapsing for $\W_{k_q}(\sli_{2q},f_{[2,q]})$.
\item There is an isomorphism of vertex algebras
\[
\W_{k_q}(\sli_{2q},f_{[2,q]})\;\cong\;\W_{-5/2}(\sli_4,f_{[2,2]})
\]
mapping $J^\xi\mapsto J^\xi$ and $\tG^\xi\mapsto\tG^\xi$ for $\xi\in\sli_2$. {In particular, $\W_{k_q}(\sli_{2q},f_{[2,q]})\cong\operatorname{Com}(\Hc,\mathcal S(2))$.}
\end{enumerate}
\end{mainthm}

We also show that in the simple quotient the $\lambda$-brackets of the $\tG^\xi$ take the $q$-independent form
\[
[\tG^\xi{}_\lambda\tG^\eta]=-\frac{\lambda^3}{6}(\xi|\eta)+\frac{\lambda^2}{2}J^{[\xi,\eta]}+\lambda\Bigl((\xi|\eta)L+\tfrac12\no{J^\xi J^\eta}+\tfrac14\partial J^{[\xi,\eta]}\Bigr)+\tG^\xi_{(0)}\tG^\eta ,
\]
with $L$ the Sugawara vector of $V^{-1}(\sli_2)$ and explicit $(0)$-products in $V^{-1}(\sli_2)$ (Propositions~\ref{prop:r-ward} and~\ref{prop:r-zero}).

\subsection{The decomposition at \texorpdfstring{$k^{(1)}_{m,n}$}{the level k(1)}}
Let $n\ge2$ and $k=k^{(1)}_{m,n}$. The $\sli_n$-level of $\mathcal V(\gn)$ is $k_1=k+m-1$, so that $k_1+n=\frac{n-1}{m+1}$, and $\W_k$ is the direct sum of the eigenspaces $\W_k^{(\ell)}=\ker(H_{(0)}-\ell)$, $\ell\in\Z$. For a dominant integral weight $\lambda$ of $\sli_n$ let $\mathcal L(\lambda)$ be the irreducible highest weight $V^{k_1}(\sli_n)$-module whose top component is the irreducible $\sli_n$-module $V_\lambda$, and let $\mathcal F_\ell$ be the irreducible highest weight module for the Heisenberg vertex algebra generated by $J^{\{\varpi\}}$ on which $J^{\{\varpi\}}_{(0)}$ acts by $\tfrac Nm\ell$. If $\frac{m+1}{n-1}\notin\Z$, then by \cite[Thm.~8.2]{AMP23} and Theorem~\ref{thm:B} every $\W_k^{(\ell)}$ is irreducible: it is $\mathcal L(\ell\omega_1)\otimes\mathcal F_\ell$ for $\ell\ge0$ and $\mathcal L(-\ell\omega_{n-1})\otimes\mathcal F_\ell$ for $\ell<0$. In the remaining case the decomposition is infinite.
The integrality of $\frac{m+1}{n-1}$ enters as follows. For the Dynkin grading, the conformal weights of $\W_k^{(\ell)}$ lie in $\frac{m+1}{2}|\ell|+\Z_{\ge0}$, while a highest weight vector for $\mathcal V(\gn)$ of type $a\omega_1+b\omega_{n-1}$ in $\W_k^{(a-b)}$ has conformal weight $\frac{m+1}{2}(a+b)+\frac{m+1}{n-1}\,ab$ (see \eqref{eq:F-hab}). These weights are compatible with the grading for all $a,b\ge0$ precisely when $\frac{m+1}{n-1}\in\Z$.

\begin{mainthm}\label{thm:F}
Let $n\ge2$ and $k=k^{(1)}_{m,n}$, and assume that $n-1$ divides $m+1$. Then, as a $\mathcal V(\gn)$-module,
\[
\W_k(\sli_{m+n},f_{m,n})\;\cong\;\bigoplus_{a,b\ge0}\mathcal L(a\omega_1+b\omega_{n-1})\otimes\mathcal F_{a-b}.
\]
In particular, $\W_k^{(\ell)}$ is the direct sum of the modules $\mathcal L\bigl((\ell^++s)\omega_1+(\ell^-+s)\omega_{n-1}\bigr)\otimes\mathcal F_\ell$, $s\ge0$, where $\ell^\pm=\max(\pm\ell,0)$.
\end{mainthm}

For $n=2$, $\W_k$ is the vertex algebra $\mathcal R^{(m+1)}$ of \cite{ACGY} (see \cite[Thm.~8.5]{AMP23}), and Theorem~\ref{thm:F} is the decomposition of $\mathcal R^{(p)}$ obtained there. For $m=1$ and $n=3$ it describes $L_{-2}(\sli_4)$ as a module over its affine vertex subalgebra of type $\gl_3$: every $\mathcal L(\lambda)$ occurs exactly once. {This conformal embedding was listed as an open case in \cite[Remark~5.1(1)]{AKMPP16}.}

\subsection{Proofs of the results on collapsing levels and the module decomposition}\label{strat}
In both cases non-collapsing is detected by a non-zero pairing between two generators (Lemma~\ref{lem:noncollapsing}), which we compute in an explicit free field realisation. For hook type we use the Miura map of the even good grading and Genra's parabolic induction \cite{Gen20}, which removes the last column of the pyramid. Primarity forces the image of $G^-$ to be $(\psi-1)\partial G'^-+E\cdot G'^- -\no{h\,G'^-}$ for generic $\psi$, and each step multiplies $\lambda$ by $m(\psi-1)-n$; a closedness argument, not needed for Theorem~\ref{thm:B}, covers the remaining values of $\psi$. For the rectangular case we use the free generators of Arakawa and Molev \cite{AM}. In the simple quotient, the products $\tG^\xi_{(n)}\tG^\eta$ with $n\ge1$ are determined by the commutators with the modes of $L$ and $J^\zeta$, and the $(0)$-products by the absence of affine primary vectors of conformal weight three. We conclude by comparison with the case $q=2$, since a simple vertex algebra is determined by the $\lambda$-brackets of a set of generators.

For Theorem~\ref{thm:F} we study the products of the submodules generated by $G^+_i$ and $G^-_i$. The finite-dimensional Pieri rule and the Sugawara conformal weights give the possible highest weights and bound their multiplicities. To prove that each occurs we compute a coefficient of the four-point Knizhnik--Zamolodchikov equation at the positive integer $(m+1)/(n-1)$.

Section~\ref{sec:prelim} contains conventions and two general lemmas. Sections~\ref{sec:hook} and~\ref{sec:rect} treat the hook-type and rectangular cases, respectively. Section~\ref{sec:decomp} gives the proof of Theorem~\ref{thm:F}. Appendix~\ref{app:F} contains the regularity argument for the Knizhnik--Zamolodchikov equation and the calculation of the four-point coefficient.

\section{Preliminaries}\label{sec:prelim}

For a Lie algebra $\mathfrak a$ with invariant symmetric form $B$ we write
$u(r)=u\otimes t^r$ for $u\in\mathfrak a$ and $r\in\Z$. The Lie algebra
$\widehat{\mathfrak a}=(\mathfrak a\otimes\C[t,t^{-1}])\oplus\C K$ has central element $K$ and bracket
\[
[u(r),v(s)]=[u,v](r+s)+r\delta_{r+s,0}B(u,v)K .
\]
On a module of level $k$, $K$ acts as $k\,\mathrm{Id}$. When the level is included in the form $B$, we take $K$ to act as the identity.
For a vertex algebra we write
\[
Y(a,z)=\sum_{n\in\Z}a_{(n)}z^{-n-1},\qquad [a_\lambda b]=\sum_{n\ge0}\frac{\lambda^n}{n!}\,a_{(n)}b,\qquad \no{ab}=a_{(-1)}b,
\]
and $\partial$ for the translation operator. Normally ordered products of several factors are nested from the right: $\no{abc}=\no{a\no{bc}}$. We use freely, for $p\ge0$,
\begin{gather}
a_{(p)}(b_{(-1)}c)=b_{(-1)}(a_{(p)}c)+\sum_{i\ge0}\tbinom{p}{i}(a_{(i)}b)_{(p-1-i)}c,\qquad a_{(p)}\partial b=\partial(a_{(p)}b)+p\,a_{(p-1)}b,\label{eq:wick}\\
(\partial a)_{(p)}=-p\,a_{(p-1)},\qquad b_{(p)}a=\sum_{i\ge0}\tfrac{(-1)^{p+i+1}}{i!}\partial^i(a_{(p+i)}b)\quad(a,b\text{ even}),\label{eq:skew}
\end{gather}
and the commutator formula $[a_{(p)},b_{(r)}]=\sum_{i\ge0}\binom{p}{i}(a_{(i)}b)_{(p+r-i)}$.

For a conformal vector $L$ we denote by $V_d$ the $d$-eigenspace of $L_{(1)}$ on a vertex algebra $V$. With the conformal vectors used below, the $\W$-algebras are $\Z_{\ge0}$-graded and their conformal weight-zero space is $\C\vac$. Hence each of them has a unique maximal ideal (every ideal is stable under $L_{(1)}$, hence graded, and a proper ideal does not meet $\C\vac$).
Let $\g$, $f$, $k$ be as in the introduction, and let $L$ be the conformal vector of $\W^k(\g,f)$ attached to a good grading for which $\W^k(\g,f)$ is $\Z_{\ge0}$-graded with weight-zero space $\C\vac$ and the fields $J^{\{a\}}$ have weight one. We call a vector $u$ \emph{affine primary} if $J^{\{a\}}_{(n)}u=0$ for all $a\in\gn$ and $n\ge1$.

\begin{lemma}\label{lem:noncollapsing}
Let $u\in\W^k(\g,f)$ be an affine primary vector, homogeneous of positive conformal weight. If $u_{(p)}v\in\C^\times\vac$ for some $v\in\W^k(\g,f)$ and $p\in\Z$, then $k$ is not collapsing.
\end{lemma}

\begin{proof}
Assume $\W_k(\g,f)=\mathcal V_k(\gn)$ and let $\bar u$ be the image of $u$. Let $U$ be the span of the vectors $J^{\{a_1\}}_{(n_1)}\cdots J^{\{a_r\}}_{(n_r)}\bar u$ for $r\ge0$, $a_i\in\gn$ and $n_i\in\Z$. Since $\W_k(\g,f)$ is generated by the images of the $J^{\{a\}}$, $U$ is stable under all modes of all its elements, in particular under $\partial=L_{(0)}$; hence $U$ is an ideal. Since $J^{\{a\}}_{(n)}\bar u=0$ for $a\in\gn$ and $n\ge1$, the commutation relations of $\widehat{\gn}$ give the same span with all $n_i\le0$. Every such vector has conformal weight at least that of $u$, so $\vac\notin U$. By simplicity $U=0$, i.e.\ $\bar u=0$. But then the image of $u_{(p)}v$, a non-zero multiple of $\vac$, vanishes, which is absurd.
\end{proof}

\begin{lemma}\label{lem:noprimaries}
Let $V$ be a vertex algebra with conformal vector $L$ and finite-dimensional $L_{(1)}$-eigenspaces. Let $\mathfrak a$ be a simple Lie algebra with invariant form $(\cdot|\cdot)$, and let $V^{\kappa}(\mathfrak a)\to V$ be a homomorphism with $\kappa\ne-h^\vee_{\mathfrak a}$ such that the images $J^\xi$ of the generators $\xi\in\mathfrak a$ are primary of weight one, and such that $L$ equals the Sugawara vector of $V^\kappa(\mathfrak a)$. Let $v\in V$ be affine primary with $L_{(1)}v=\Delta v$. If $\Delta\neq\frac{(\mu|\mu+2\rho)}{2(\kappa+h^\vee_{\mathfrak a})}$ for every dominant integral weight $\mu$ of $\mathfrak a$, then $v=0$. In particular, for $\mathfrak a=\sli_2$ and $\kappa=-1$ the affine primary vectors have conformal weights in $\{s(s+1):s\in\frac12\Z_{\ge0}\}$; there are no non-zero affine primary vectors of conformal weight $3$.
\end{lemma}

\begin{proof}
This follows from \cite[(3.9)]{AMP23}, since the affine primary vectors $v$ with $L_{(1)}v=\Delta v$ span a finite-dimensional $\mathfrak a$-module. For $\sli_2$ at level $-1$ one has $\frac{(\mu|\mu+2\rho)}{2(\kappa+2)}=s(s+1)$, where $2s$ is the eigenvalue of $h$ on a highest weight vector, and $s(s+1)=3$ has no solution with $s\in\frac12\Z_{\ge0}$.
\end{proof}

\section{Collapsing levels of hook-type \texorpdfstring{$\W$}{W}-algebras}\label{sec:hook}

It is convenient to work with $\gl_N$ and the invariant form
\[
B_k(a,b)=k\,\tr(ab)+\tr(a)\tr(b).
\]
Since $B_k(\one_N,\sli_N)=0$ and $B_k(\one_N,\one_N)=N\psi\ne0$, we have $\W^k(\gl_N,f)\cong\W^k(\sli_N,f)\otimes\Mh$, where $\Mh$ is the (simple) Heisenberg vertex algebra generated by $J^{\{\one_N\}}$. All statements of the introduction are insensitive to this tensor factor, and in this section $\W^k$ denotes $\W^k(\gl_N,f)$, with maximal ideal $M$ (the old one tensored with $\Mh$).

\begin{figure}[ht]
\centering
\begin{tikzpicture}[x=1.1cm,y=0.8cm,>=stealth]
  \foreach \i/\lab in {0/{v_*},1/{w_2},2/{w_3},4/{w_m}} {
    \draw (\i-0.5,-0.5) rectangle (\i+0.5,0.5);
    \node at (\i,0) {$\lab$};
  }
  \draw[densely dotted] (2.5,0.5) -- (3.5,0.5) (2.5,-0.5) -- (3.5,-0.5);
  \node at (3,0) {$\cdots$};
  \foreach \j/\lab in {1/{v_n},3/{v_1}} {
    \draw (-0.5,\j-0.5) rectangle (0.5,\j+0.5);
    \node at (0,\j) {$\lab$};
  }
  \draw[densely dotted] (-0.5,1.5) -- (-0.5,2.5) (0.5,1.5) -- (0.5,2.5);
  \node at (0,2.07) {$\vdots$};
  \draw[->] (0.2,-0.62) to[bend right=55] node[below=-1pt] {$\scriptstyle f$} (0.8,-0.62);
  \foreach \i in {1,2,3} \draw[->] (\i+0.2,-0.62) to[bend right=55] (\i+0.8,-0.62);
  \foreach \i/\lab in {0/{\Cc_1},1/{\Cc_2},2/{\Cc_3},3/{\cdots},4/{\Cc_m}}
    \node at (\i,-1.55) {$\lab$};
  \foreach \i/\lab in {0/{\tfrac{m-1}{2}},1/{\tfrac{m-3}{2}},2/{\tfrac{m-5}{2}},3/{\cdots},4/{\tfrac{1-m}{2}}}
    \node at (\i,-2.25) {$\lab$};
  \node[anchor=east] at (-0.55,-1.55) {\small column};
  \node[anchor=east] at (-0.55,-2.25) {\small eigenvalue of $x$};
\end{tikzpicture}
\caption{The pyramid of $(m,1^n)$, the action of $f$ and the grading $x$.}\label{fig:pyramid}
\end{figure}
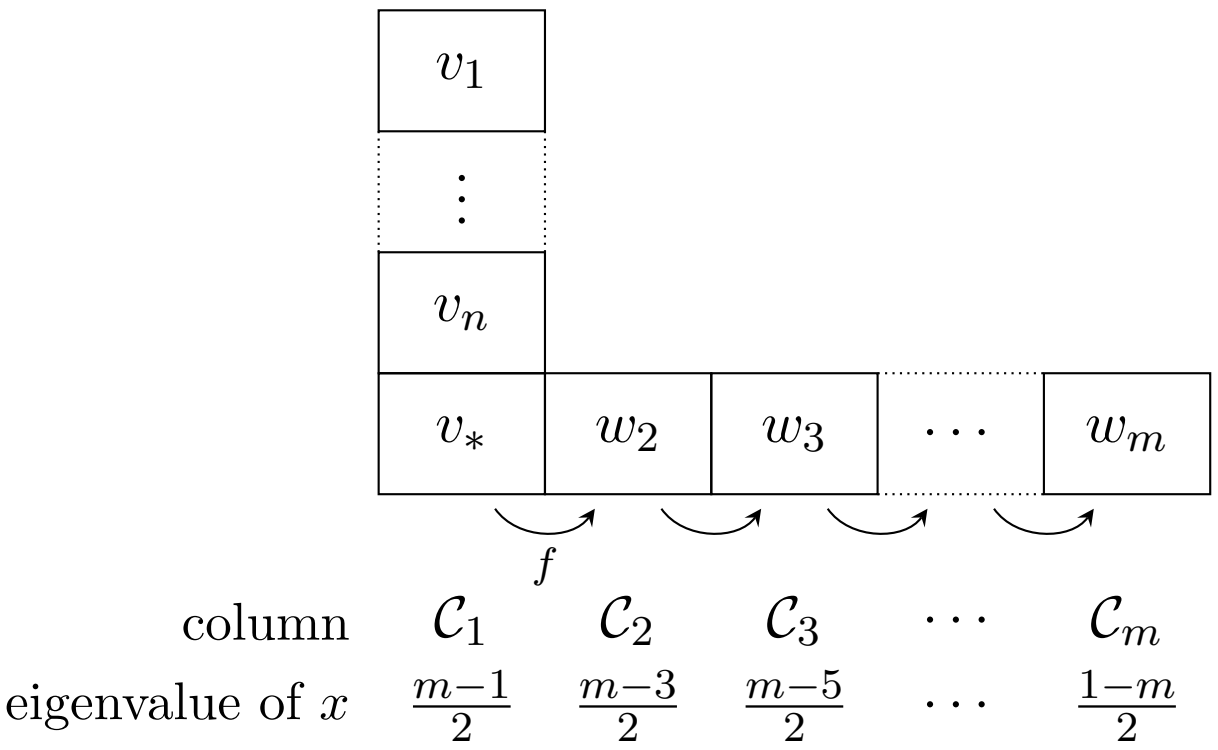

Fix a basis $v_1,\dots,v_n,v_*,w_2,\dots,w_m$ of $\C^N$ and put $w_1:=v_*$. We place these vectors in the boxes of the left-justified pyramid of the partition $(m,1^n)$ as in Figure~\ref{fig:pyramid}: the bottom row is $w_1,\dots,w_m$, and the first column is $v_1,\dots,v_n,v_*$.

Let $f=\sum_{c=1}^{m-1}E_{w_{c+1}w_c}$. Thus $f$ sends each box to its right neighbour, or to $0$ if there is none: $w_1\mapsto w_2\mapsto\cdots\mapsto w_m\mapsto0$, and $f(v_a)=0$ for $1\le a\le n$. The columns of the pyramid are
\[
\Cc_1=\{v_1,\dots,v_n,v_*\},\qquad \Cc_c=\{w_c\}\ (2\le c\le m),
\]
of heights $q_1=n+1$ and $q_c=1$ ($c\ge2$). Let $P_c$ be the projection onto the span $\langle\Cc_c\rangle$ of $\Cc_c$ along the other columns, and let $x$ act on $\langle\Cc_c\rangle$ by the eigenvalue shown in Figure~\ref{fig:pyramid}:
\[
x=\sum_{c=1}^m\Bigl(\frac{m+1}{2}-c\Bigr)P_c .
\]
Then $\ad x$ is an even good grading for $f$ \cite{EK}, $f\in\g_{-1}$, and
\[
\g_0=\gl\langle\Cc_1\rangle\oplus\gl\langle\Cc_2\rangle\oplus\cdots\oplus\gl\langle\Cc_m\rangle\cong\gl_{n+1}\oplus\gl_1^{\,m-1},\qquad \g_{>0}=\bigoplus_{c<d}\Hom(\langle\Cc_d\rangle,\langle\Cc_c\rangle).
\]
We write $E_{ab}=E_{v_av_b}$ for $a,b\in\{1,\dots,n,*\}$, $h_c=E_{w_cw_c}$ for $2\le c\le m$, and $\Etr=\sum_{a=1}^nE_{aa}$. Then
\[
\gn=\gl_n\oplus\C\one_N,\qquad \gl_n=\operatorname{span}\{E_{ab}:1\le a,b\le n\},
\]
$\Etr$ is central in $\gn$, and the element $\varpi$ of \cite{AMP23} is $\varpi=\frac Nm\Etr-\frac nm\one_N$.
The centraliser of $f$ is
\[
\g^f=\C[f]\oplus\gl_n\oplus U^+\oplus U^-,\qquad U^+=\operatorname{span}\{E_{a*}\},\quad U^-=\operatorname{span}\{E_{w_m a}\},
\]
where $f^j\in\g_{-j}$, $f^0=\one_N-\Etr$, $\gl_n,U^+\subset\g_0$ and $U^-\subset\g_{1-m}$. For $m=1$, $w_m=v_*$ and $U^-=\operatorname{span}\{E_{*a}\}$.

Let $L$ be the conformal vector of $\W^k$ attached to $x$ \cite{KRW,KW}.
By \cite[Thm.~4.1]{KW}, in the $\gn$-equivariant form of \cite[Thm.~4.1]{AMP23}, whose proof applies to any good grading, there is an injective $\gn$-equivariant linear map $\Phi:\g^f\to\W^k$ with the following properties:
\begin{itemize}
\item $\Phi(\g^f)$ strongly and freely generates $\W^k$;
\item $\Phi(\g^f\cap\g_{-j})$ consists of $L_{(1)}$-eigenvectors of conformal weight $1+j$;
\item $\Phi(a)=J^{\{a\}}$ for $a\in\gn$.
\end{itemize}
We put
\[
G^+_a:=\Phi(E_{a*}),\qquad G^-_b:=\Phi(E_{w_mb}),\qquad W_{j+1}:=\Phi(f^j)\ (1\le j\le m-1),
\]
and for $e\in\Z$ we write $\W^k[e]$ for the eigenspace of $J^{\{\Etr\}}_{(0)}$ with eigenvalue $e$. Since $J^{\{\one_N\}}_{(0)}=0$ and $\varpi=\frac Nm\Etr-\frac nm\one_N$, we have $H_{(0)}=J^{\{\Etr\}}_{(0)}$.

\begin{lemma}\label{lem:gens}
\begin{enumerate}[(i)]
\item $J^{\{\Etr\}}_{(0)}$ is diagonalisable with integer eigenvalues, and $\W^k=\bigoplus_e\W^k[e]$. The generators have the following conformal weights and $H_{(0)}$-eigenvalues.

\smallskip
\begin{center}
\begin{tabular}{ccccc}
\toprule
 & $J^{\{a\}}\ (a\in\gn)$ & $G^+_a$ & $W_{j+1}$ & $G^-_b$\\
\midrule
weight & $1$ & $1$ & $j+1$ & $m$\\
$H_{(0)}$-eigenvalue & $0$ & $+1$ & $0$ & $-1$\\
\bottomrule
\end{tabular}
\end{center}
\smallskip

\item $\W^k[0]$ has weight-$0$ space $\C\vac$. The lowest conformal weight occurring in $\W^k[1]$ (resp.\ $\W^k[-1]$) is $1$ (resp.\ $m$), and the corresponding weight space is $\operatorname{span}\{G^+_a\}$ (resp.\ $\operatorname{span}\{G^-_b\}$).
\item $G^\pm_a$ are primary for $L$ and affine primary, i.e.\ $L_{(j+1)}G^\pm_a=0=J^{\{u\}}_{(j)}G^\pm_a$ for $j\ge1$ and $u\in\gn$. Moreover $J^{\{\one_N\}}_{(0)}G^\pm_a=0$.
\item $J^{\{E_{cd}\}}_{(0)}G^+_a=\delta_{da}G^+_c$ and $J^{\{E_{cd}\}}_{(0)}G^-_b=-\delta_{bc}G^-_d$. Consequently there is $\lambda=\lambda_{m,n}(k)\in\C$ with $(G^+_a)_{(m)}G^-_b=\lambda\,\delta_{ab}\vac$.
\end{enumerate}
\end{lemma}

\begin{proof}
For (i) and (iv), equivariance gives the action of $J^{\{u\}}_{(0)}$ on $\Phi(\g^f)$ for each $u\in\gn$. In particular, the $H_{(0)}$-eigenvalue of every normally ordered monomial in derivatives of these generators is the sum of the eigenvalues of its factors, since $H_{(0)}$ is a derivation commuting with $\partial$. The pairing $(G^+_a,G^-_b)\mapsto$ (coefficient of $\vac$ in $(G^+_a)_{(m)}G^-_b$) is $\gl_n$-invariant, because $J^{\{u\}}_{(0)}$ is a derivation of all products and kills $\vac$; the weight count $1+m-m-1=0$ shows that the product is a multiple of $\vac$.

For (ii), a monomial in derivatives of the generators belonging to $\W^k[-1]$ contains one more factor $G^-$ than factors $G^+$, so its weight is at least $m$, with equality only for $G^-_b$ itself. The other cases are analogous.

For (iii), both $L$ and $J^{\{u\}}$ lie in $\W^k[0]$. For $J^{\{u\}}$ this holds because $\Etr$ is central in $\gn$. For $L$, \eqref{eq:skew} gives $J_{(0)}L=-L_{(0)}J+\partial(L_{(1)}J)-\frac12\partial^2(L_{(2)}J)=0$ for every field $J$ of weight one. Hence the modes in question map the lowest weight space of $\W^k[\pm1]$ to vectors of lower weight in $\W^k[\pm1]$, which vanish by (ii). The last claim holds because $\one_N$ is central in $\gl_N$.
\end{proof}

\begin{lemma}\label{lem:reduction}
Let $\W^k[\ne0]=\bigoplus_{e\ne0}\W^k[e]$.
\begin{enumerate}[(a)]
\item $\W^k[\neq0]\subset M$ if and only if $G^\pm_a\in M$ for all $a$.
\item If $G^+_a\in M$ or $G^-_a\in M$ for some $a$, then $\lambda=0$.
\item If $k$ is collapsing, then $\W^k[\ne0]\subset M$; in particular $\lambda=0$.
\end{enumerate}
\end{lemma}

\begin{proof}
(a) A monomial in derivatives of the generators with nonzero $H_{(0)}$-eigenvalue contains a factor $\partial^iG^\pm_a$. Since $M$ is a $\partial$-stable ideal, $u_{(-1)}v\in M$ whenever $u\in M$ or $v\in M$.

(b) By \eqref{eq:skew} and weights, $(G^-_a)_{(m)}G^+_a=(-1)^{m+1}(G^+_a)_{(m)}G^-_a=(-1)^{m+1}\lambda\vac$. If $G^+_a\in M$, this vector lies in $M$, and $\vac\notin M$, so $\lambda=0$. The case $G^-_a\in M$ is the same.

(c) $J^{\{\Etr\}}_{(0)}$ is a derivation killing the generators $J^{\{u\}}$ ($u\in\gn$) of $V^{\beta_k}(\gn)$, so it kills $\mathcal V(\gn)$. It acts by $e$ on the image of $\W^k[e]$ in $\W_k$. Hence, if $\W_k=\mathcal V(\gn)$, the image of $\W^k[e]$ vanishes for $e\ne0$. Then (b) applies.
\end{proof}

Let $\tau_k=B_k+\frac12\kappa_{\gl_N}-\frac12\kappa_{\g_0}$ on $\g_0$, where $\kappa$ denotes Killing forms. Since $\kappa_{\gl_q}(a,b)=2q\tr(ab)-2\tr a\tr b$, the form $\tau_k$ is column-diagonal:
\begin{equation}\label{eq:tau}
\tau_k(a,b)=\sum_{c=1}^m\bigl((\psi-q_c)\tr(a_cb_c)+\tr(a_c)\tr(b_c)\bigr),\qquad a=\sum_c a_c,\ b=\sum_cb_c,\ a_c,b_c\in\gl\langle\Cc_c\rangle.
\end{equation}
Hence $V^{\tau_k}(\g_0)=V^{\tau}(\gl\langle\Cc_1\rangle)\otimes\Hc_2\otimes\cdots\otimes\Hc_m$, with $\lambda$-brackets
\begin{equation}\label{eq:levels}
[{E_{ab}}_\lambda E_{cd}]=\delta_{bc}E_{ad}-\delta_{da}E_{cb}+\lambda\bigl((\psi-n-1)\delta_{bc}\delta_{ad}+\delta_{ab}\delta_{cd}\bigr),\qquad [{h_c}_\lambda h_d]=\lambda\psi\,\delta_{cd}.
\end{equation}
The Sugawara vector of $V^{\tau_k}(\g_0)$ is $L^\sug=\frac1{2\psi}\sum_{c}\sum_{i,j\in \Cc_c}\no{E_{ij}E_{ji}}$: for $\gl_q$ with form $(\psi-q)\tr+\tr\otimes\tr$, the $\sli_q$ part contributes $\frac1{2\psi}(\sum\no{E_{ij}E_{ji}}-\frac1q\no{\one\one})$ and the centre $\frac1{2q\psi}\no{\one\one}$.

Let $\mu:\W^k\to V^{\tau_k}(\g_0)$ be the Miura map \cite{KW,Gen17}: $\W^k$ is a vertex subalgebra of $V^{\tau_k}(\g_{\le0})$, and $\mu$ is the restriction of the projection induced by $\g_{\le0}\to\g_0$. We use:
\begin{enumerate}[(M1)]
\item $\mu$ is injective for every $k\neq-N$ \cite[Lemma~5.3]{Gen17}. This is stated for $\sli_N$; the $\gl_N$ case follows by tensoring with $\Mh$.
\item $\mu(J^{\{u\}})=u$ for $u\in\gn$. Indeed $J^{\{u\}}=J^{(u)}$ for $u\in\gn$ \cite[Thm.~2.1]{KW}, and $\mu(J^{(u)})=u$. In particular the level of $\gn$ in $\W^k$ is $\tau_k|_{\gn}$; e.g.\ the level of $\sli_n$ is $\psi-n-1=k+m-1$, as in \cite{AMP23}.
\item \cite[Cor.~3.1]{KW22}: $\mu(L)=L^\sug+\partial y$, where
\[
y=x-\psi^{-1}\rho_{>0},\qquad \tr(\rho_{>0}\,a)=\tfrac12\tr\bigl(\ad a|_{\g_{>0}}\bigr)\ \ (a\in\g_0).
\]
Here $\rho_{>0}$ lies in the centre $\mathfrak z(\g_0)=\operatorname{span}\{P_1,\dots,P_m\}$, and the vector $\frac1{2\psi}\sum_{j}\no{u^ju_j}$ of \cite{KW22} (dual bases of $\g_0$ for $\tr$) is our $L^\sug$. (The result of \cite{KW22} is applied to $\sli_N$ and tensored with the Sugawara vector of $J^{\{\one_N\}}$. A possible discrepancy in the coefficient of $\partial J^{\{\one_N\}}$ is immaterial below, because $G^\pm$ commute with $J^{\{\one_N\}}$; see Proposition~\ref{prop:conditions}(iii).)
Explicitly $y=\sum_cy_cP_c$ with $y_c=\frac{m+1}2-c-\frac1{2\psi}\bigl(\sum_{d>c}q_d-\sum_{d<c}q_d\bigr)$; in particular
\begin{equation}\label{eq:y}
y_1=\frac{(m-1)(\psi-1)}{2\psi},\qquad y_m=\frac{1-m}2+\frac{N-1}{2\psi},\qquad \sum_c q_cy_c=\tr(y)=\frac{n(m-1)}2 .
\end{equation}
\end{enumerate}
Since $y$ is central in $\g_0$, the generator corresponding to each $u\in\g_0$ satisfies
\begin{equation}\label{eq:L-generators}
\mu(L)_{(0)}u=\partial u,\qquad \mu(L)_{(1)}u=u,\qquad \mu(L)_{(2)}u=-2\tau_k(y,u)\vac .
\end{equation}
In particular $\mu(L)_{(1)}$ is the total mode degree, and $\mu$ preserves conformal weights.

\begin{enumerate}[(M1)]\setcounter{enumi}{3}
\item $\mu(G^+_a)\in\C^\times E_{a*}$. By (M2), $\mu$ is $\gl_n$-equivariant. In conformal weight one the eigenspace of $\Etr_{(0)}$ with eigenvalue one is $\operatorname{span}\{E_{a*}\}$, and $\mu(G^+_a)\ne0$ by (M1).
\end{enumerate}

Let $\W':=\W^{k+1}(\gl_{N-1},f')$, where $f'$ is the hook nilpotent of type $(m-1,1^n)$ realised on the first $m-1$ columns. Note that $\W'$ has the same $\psi$. We write $J'^{\{u\}}$, $G'^\pm_a$, $L'$, $\mu'$ for the corresponding weight-one fields, fields $G^\pm_a$, conformal vector and Miura map, and
\[
T:=J'^{\{\one_{N-1}\}},\qquad h:=h_m .
\]
Let $\Hc$ be the Heisenberg vertex algebra generated by $h$, with $[h_\lambda h]=\lambda\psi$. By \eqref{eq:tau}, $\mu'\otimes\mathrm{id}$ and $\mu$ take values in the same vertex algebra $V^{\tau_{k+1}}(\g'_0)\otimes\Hc=V^{\tau_k}(\g_0)$.

\begin{theorem}\label{thm:genra}\cite[Thm.~6.1, Prop.~6.2]{Gen20}
For every $k$ there is a unique vertex algebra homomorphism $\Delta:\W^k\to\W'\otimes\Hc$ with $\mu=(\mu'\otimes\mathrm{id})\circ\Delta$, and $\Delta$ is injective.
\end{theorem}

Here we use our normalisation $B_k$ of the form on the centre of $\gl_N$, for which the levels of \cite[Thm.~6.1]{Gen20} satisfy $k+N=k_1+N_1=k_2+N_2$. In any case, the normalisation only affects the Heisenberg factors generated by the identity matrices.

\begin{lemma}\label{lem:Delta}
\begin{enumerate}[(a)]
\item $\Delta(J^{\{u\}})=J'^{\{u\}}$ for $u\in\gl_n$, and $\Delta(J^{\{\one_N\}})=T+h$. Hence $\Delta$ is $\gl_n$-equivariant, and $\Delta(\W^k[e])\subset\W'[e]\otimes\Hc$.
\item $\Delta(G^+_a)\in\C^\times G'^+_a$.
\item $\Delta(L)=L'+\frac1{2\psi}\no{hh}+\partial(uT+vh)$ with
\[
u=\frac{\psi-1}{2\psi},\qquad v=\frac{1-m}2+\frac{N-1}{2\psi}.
\]
\item In $\W'\otimes\Hc$, for $1\le a,b,c,d\le n$:
\begin{gather*}
E_{ab(1)}E_{cd}=(\psi-n-1)\delta_{bc}\delta_{ad}+\delta_{ab}\delta_{cd},\qquad T_{(1)}E_{cd}=\psi\delta_{cd},\\
T_{(1)}T=\psi(N-1),\qquad h_{(1)}h=\psi,\qquad T_{(1)}h=0,
\end{gather*}
where $E_{ab}$ stands for $J'^{\{E_{ab}\}}$. The fields $T$ and $h$ have trivial $(0)$-products with everything.
\item Put $\bL=\Delta(L)$. Then
\begin{gather*}
\bL_{(2)}E_{cd}=-\delta_{cd}(m-1)(\psi-1),\qquad \bL_{(2)}h=(m-1)\psi-N+1,\\
\bL_{(2)}T=-n\psi(m-2)-(\psi-1)(N-1),
\end{gather*}
$\bL_{(0)}=\partial$ and $\bL_{(1)}=\mathrm{id}$ on $E_{cd},T,h$, and $\bL_{(2)}G'^-_b=0$, $\bL_{(1)}G'^-_b=(m-1)G'^-_b$.
\end{enumerate}
\end{lemma}

\begin{proof}
(a) By (M2), $\mu(J^{\{u\}})=u=(\mu'\otimes\mathrm{id})(J'^{\{u\}})$ for $u\in\gl_n$, and $\mu(J^{\{\one_N\}})=\sum_cP_c=(\mu'\otimes\mathrm{id})(T+h)$. Conclude by injectivity of $\mu'\otimes\mathrm{id}$.

(b) Follows from (M4) for $\W^k$ and for $\W'$.

(c) By (M3), $\mu(L)-(\mu'\otimes\mathrm{id})\bigl(L'+\frac1{2\psi}\no{hh}\bigr)=\partial(y-y')$, where $y'$ is the vector of (M3) for $\W'$, extended by $0$ on $\Cc_m$. From the explicit formula, $y_c-y'_c=\frac12-\frac1{2\psi}=u$ for $c\le m-1$, and $y_m=v$. Since $(\mu'\otimes\mathrm{id})(T)=\sum_{c<m}P_c$, the claim follows.

(d) This is \eqref{eq:levels}.

(e) By \eqref{eq:L-generators} for $\W'$, $L'_{(2)}E_{cd}=-2\tau(y',E_{cd})=-2\psi y'_1\delta_{cd}=-(m-2)(\psi-1)\delta_{cd}$ and $L'_{(2)}T=-2\psi\tr(y')=-n\psi(m-2)$, using \eqref{eq:y} with $m-1$ in place of $m$. Now add the contribution $-2(uT+vh)_{(1)}$ of $\partial(uT+vh)$ and use (d). The last two identities follow from Lemma~\ref{lem:gens}(iii) for $\W'$, since $(uT+vh)_{(j)}G'^-_b=0$ for $j\ge0$.
\end{proof}

\begin{lemma}\label{lem:propagation}
If $\W'[\ne0]$ is contained in the maximal ideal $M'$ of $\W'$, then $\W^k[\ne0]\subset M$.
\end{lemma}

\begin{proof}
$M'\otimes\Hc$ is an ideal of $\W'\otimes\Hc$ not containing $\vac$, so $I:=\Delta^{-1}(M'\otimes\Hc)$ is a proper ideal of $\W^k$; hence $I\subset M$. By Lemma~\ref{lem:Delta}(a), $\Delta(\W^k[\ne0])\subset\W'[\ne0]\otimes\Hc\subset M'\otimes\Hc$. Thus $\W^k[\ne0]\subset I\subset M$.
\end{proof}

In $\W'\otimes\Hc$ consider, for $1\le b\le n$, the five vectors
\[
X^1_b=\partial G'^-_b,\quad X^2_b=\no{\Etr G'^-_b},\quad X^3_b=\sum_{c=1}^n\no{E_{cb}G'^-_c},\quad X^4_b=\no{h\,G'^-_b},\quad X^5_b=\no{T\,G'^-_b}.
\]

\begin{lemma}\label{lem:ansatz}
There are $A,B,B',C,D\in\C$, independent of $b$, such that
\[
\Delta(G^-_b)=A\,X^1_b+C\,X^2_b+D\,X^3_b+B\,X^4_b+B'\,X^5_b .
\]
\end{lemma}

\begin{proof}
By Lemma~\ref{lem:Delta}(a),(c), $\Delta(G^-_b)$ has conformal weight $m$ and $\Etr_{(0)}\Delta(G^-_b)=-\Delta(G^-_b)$; note that $\bL_{(1)}$ is the natural weight operator of $\W'\otimes\Hc$, because $(\partial(uT+vh))_{(1)}=-(uT+vh)_{(0)}=0$. It also transforms like $G'^-_b$ under $\gl_n$. By Lemma~\ref{lem:gens} for $\W'$, a monomial in derivatives of the generators of $\W'\otimes\Hc$ of conformal weight $m$ and $\Etr_{(0)}$-eigenvalue $-1$ is either $\partial G'^-_c$ or $\no{Y G'^-_c}$ with $Y$ of weight one and $\Etr_{(0)}Y=0$, i.e.\ $Y\in\gl_n\oplus\C T\oplus\C h$. Note that $\no{G'^+G'^-G'^-}$ has weight $2m-1>m$ when $m\ge2$. The $(\C^n)^*$-isotypic component of this space is spanned by the $X^i_b$; for $X^3_b$, use Lemma~\ref{lem:gens}(iv) to see that it transforms like $G'^-_b$. Schur's lemma gives the independence of $b$.
\end{proof}

Using \eqref{eq:wick}, Lemma~\ref{lem:gens}(iii)--(iv) for $\W'$ and Lemma~\ref{lem:Delta}(d)--(e), one computes the following products. All entries are multiples of $G'^-$, and $p\ne q$:

\begin{center}
\renewcommand{\arraystretch}{1.25}
\begin{tabular}{lcccc}
\toprule
 & $E_{pq(1)}$ & $\Etr_{(1)}$ & $(T+h)_{(1)}$ & $\bL_{(2)}$\\
\midrule
$X^1_b$ & $-\delta_{bp}G'^-_q$ & $-G'^-_b$ & $0$ & $2(m-1)G'^-_b$\\
$X^2_b$ & $0$ & $n(\psi-1)G'^-_b$ & $n\psi\,G'^-_b$ & $-\bigl(1+n(m-1)(\psi-1)\bigr)G'^-_b$\\
$X^3_b$ & $(\psi-1)\delta_{bp}G'^-_q$ & $(\psi-1)G'^-_b$ & $\psi\,G'^-_b$ & $-\bigl(n+(m-1)(\psi-1)\bigr)G'^-_b$\\
$X^4_b$ & $0$ & $0$ & $\psi\,G'^-_b$ & $\bigl((m-1)\psi-N+1\bigr)G'^-_b$\\
$X^5_b$ & $0$ & $n\psi\,G'^-_b$ & $(N-1)\psi\,G'^-_b$ & $-\bigl(n\psi(m-2)+(\psi-1)(N-1)\bigr)G'^-_b$\\
\bottomrule
\end{tabular}
\end{center}

\medskip
For instance, for $w\in\gl_n\oplus\C T\oplus\C h$ and $v=G'^-_c$ one has
\begin{gather*}
E_{pq(1)}\no{wv}=\no{w\,E_{pq(1)}v}+(E_{pq(0)}w)_{(0)}v+(E_{pq(1)}w)v,\\
\bL_{(2)}\no{wv}=\no{w\,\bL_{(2)}v}+w_{(0)}v+(\bL_{(2)}w)v .
\end{gather*}
The entry $E_{pq(1)}X^3_b$ is
\[
\sum_c\bigl([E_{pq},E_{cb}]_{(0)}G'^-_c+(\psi-n-1)\delta_{qc}\delta_{pb}G'^-_c\bigr)=(n+\psi-n-1)\delta_{bp}G'^-_q,
\]
using $\sum_cE_{cq(0)}G'^-_c=-nG'^-_q$.

\begin{proposition}\label{prop:conditions}
The coefficients of Lemma~\ref{lem:ansatz} satisfy
\begin{enumerate}[(i)]
\item ($\sli_n$-primarity, if $n\ge2$)\quad $A=(\psi-1)D$;
\item ($\Etr$-primarity)\quad $-A+n(\psi-1)C+(\psi-1)D+n\psi B'=0$;
\item ($J^{\{\one_N\}}_{(1)}G^-_b=0$)\quad $nC+D+B+(N-1)B'=0$;
\item ($L$-primarity)
\begin{multline*}
2(m-1)A-\bigl(1+n(m-1)(\psi-1)\bigr)C-\bigl(n+(m-1)(\psi-1)\bigr)D\\
+\bigl((m-1)\psi-N+1\bigr)B-\bigl(n\psi(m-2)+(\psi-1)(N-1)\bigr)B'=0 .
\end{multline*}
\end{enumerate}
Solving (i)--(iii) and substituting into (iv), the coefficient of $D$ vanishes identically, and (iv) becomes
\begin{equation}\label{eq:keyC}
C\cdot\frac{(m\psi-N+1)\bigl((m-1)\psi-N\bigr)}{\psi}=0 .
\end{equation}
\end{proposition}

\begin{proof}
By Lemma~\ref{lem:gens}(iii), $J^{\{u\}}_{(1)}G^-_b=0$ for $u\in\gn$, and $L_{(2)}G^-_b=0$. Apply $\Delta$ and use Lemma~\ref{lem:Delta}(a),(c) and the table.

Solving (i)--(iii) gives $A=(\psi-1)D$, $B'=-\frac{\psi-1}{\psi}C$ and $B=-D-nC+\frac{(N-1)(\psi-1)}{\psi}C$.

In (iv), the coefficient of $D$ becomes
\[
2(m-1)(\psi-1)-n-(m-1)(\psi-1)-\bigl((m-1)\psi-N+1\bigr)=-(m-1)-n+N-1=0 .
\]
The coefficient of $C$ becomes
\begin{multline*}
-1-n(m-1)(\psi-1)+\Bigl(m-1-\frac{N-1}{\psi}\Bigr)\bigl((m-1)\psi-N+1\bigr)\\
+\frac{\psi-1}{\psi}\bigl(n\psi(m-2)+(\psi-1)(N-1)\bigr),
\end{multline*}
which equals $\psi^{-1}(m\psi-N+1)((m-1)\psi-N)$, as one checks by expanding.
\end{proof}

\begin{proposition}\label{prop:key}
Let $n\ge2$ and $\psi\notin\{0,\frac{N-1}m,\frac N{m-1}\}$. Then
\[
\Delta(G^-_b)=D\,Y_b,\qquad Y_b:=(\psi-1)\,\partial G'^-_b+\sum_{c=1}^n\no{E_{cb}G'^-_c}-\no{h\,G'^-_b},\qquad D\ne0 .
\]
\end{proposition}

\begin{proof}
By \eqref{eq:keyC}, $C=0$; then $B'=0$, $B=-D$ and $A=(\psi-1)D$. If $D=0$, then $\Delta(G^-_b)=0$, contradicting the injectivity of $\Delta$.
\end{proof}

\begin{remark}\label{rem:n1}
For $n=1$, condition (i) is void and $X^2_1=X^3_1$. Writing $D'$ for the coefficient of $X^2_1=X^3_1$, conditions (ii)--(iv) give $B'=\psi^{-1}(A-(\psi-1)D')$, $B=-D'-(N-1)B'$, and
\[
-m\,\bigl(A-(\psi-1)D'\bigr)\bigl((m-1)\psi-N\bigr)\psi^{-1}=0 .
\]
Hence Proposition~\ref{prop:key} holds for $n=1$ and $\psi\notin\{0,\frac N{m-1}\}$, with the same $Y_1$.
\end{remark}

We are ready to prove Theorem~\ref{thm:A}.
In $V^{\tau_k}(\g_0)$ define recursively, for $1\le b\le n$,
\begin{equation}\label{eq:Pdef}
P^{(1)}_b=E_{*b},\qquad P^{(j)}_b=(\psi-1)\,\partial P^{(j-1)}_b+\sum_{c=1}^n\no{E_{cb}P^{(j-1)}_c}-\no{h_jP^{(j-1)}_b}\quad(2\le j\le m).
\end{equation}
This is the meaning of \eqref{eq:explicitG}. Note that $P^{(j)}_b$ lies in the free field algebra of the first $j$ columns, depends polynomially on $\psi$, has conformal weight $j$, and transforms like $G^-_b$ under $\gl_n$. In particular, $\Etr_{(0)}P^{(j)}_b=-P^{(j)}_b$. Moreover, its coefficient on the basis vector $\no{h_j\cdots h_2E_{*b}}$ is $(-1)^{j-1}$, so $P^{(j)}_b\ne0$ for every $\psi$.

Let
\[
\Ex_{m,n}=\{0\}\cup\bigcup_{j=2}^m\Bigl\{\frac{j+n-1}{j},\ \frac{j+n}{j-1}\Bigr\}
\]
for $n\ge2$, and $\Ex_{m,1}=\{0\}\cup\{\frac{j+1}{j-1}:2\le j\le m\}$.

\begin{proposition}\label{prop:explicit}
If $\psi\notin\Ex_{m,n}$, then $\mu(G^-_b)\in\C^\times P^{(m)}_b$, with a constant independent of $b$.
\end{proposition}

\begin{proof}
Induction on $m$.

For $m=1$, $f=0$, $\W^k=V^{\tau_k}(\gl_{n+1})$ and $\mu=\mathrm{id}$. Then $G^-_b\in\C^\times E_{*b}$ by Lemma~\ref{lem:gens}(ii).

For $m\ge2$, $\psi\notin\Ex_{m-1,n}$ and $\psi\notin\{0,\frac{N-1}{m},\frac N{m-1}\}$ (these are the terms $j=m$ of $\Ex_{m,n}$; for $n=1$ only $\frac N{m-1}$ is needed). By Proposition~\ref{prop:key}, Remark~\ref{rem:n1} and the induction hypothesis $\mu'(G'^-_c)=c'P^{(m-1)}_c$,
\[
\mu(G^-_b)=(\mu'\otimes\mathrm{id})\Delta(G^-_b)=D\Bigl((\psi-1)\partial\mu'(G'^-_b)+\sum_c\no{E_{cb}\,\mu'(G'^-_c)}-\no{h_m\,\mu'(G'^-_b)}\Bigr)=Dc'\,P^{(m)}_b ,
\]
since $\mu'\otimes\mathrm{id}$ is a vertex algebra homomorphism with $\mu'(J'^{\{E_{cb}\}})=E_{cb}$.
\end{proof}

\begin{lemma}\label{lem:top}
In $V^{\tau_k}(\g_0)$, for $1\le j\le m$, one has $(E_{a*})_{(i)}P^{(j)}_b=0$ for $i>j$ and
\[
(E_{a*})_{(j)}P^{(j)}_b=\pi_j\,\delta_{ab}\vac,\qquad \pi_j:=\prod_{i=1}^{j}\bigl(i(\psi-1)-n\bigr).
\]
\end{lemma}

\begin{proof}
The vanishing for $i>j$ holds by weight. For $j=1$, by \eqref{eq:levels},
\[
(E_{a*})_{(1)}E_{*b}=\tau_k(E_{a*},E_{*b})\vac=(\psi-n-1)\delta_{ab}\vac .
\]
Let $j\ge2$ and write $Q_c=P^{(j-1)}_c$. By \eqref{eq:wick} and weight:
\begin{itemize}
\item $(E_{a*})_{(j)}\partial Q_b=j(E_{a*})_{(j-1)}Q_b=j\pi_{j-1}\delta_{ab}\vac$;
\item $(E_{a*})_{(j)}\no{h_jQ_b}=0$, because $h_j$ commutes with $E_{a*}$;
\item $(E_{a*})_{(j)}\no{E_{cb}Q_c}=([E_{a*},E_{cb}])_{(j-1)}Q_c=-\delta_{ab}(E_{c*})_{(j-1)}Q_c=-\delta_{ab}\pi_{j-1}\vac$, because $\tau_k(E_{a*},E_{cb})=0$.
\end{itemize}
Summing over $c$ gives $\bigl(j(\psi-1)-n\bigr)\pi_{j-1}\delta_{ab}\vac$.
\end{proof}

\begin{lemma}\label{lem:closed}
For every $\psi\ne0$ one has $\mu(G^-_b)\in\C^\times P^{(m)}_b$.
\end{lemma}

\begin{proof}
As a graded vector space, $V^{\tau_k}(\g_0)$ is identified with $U(t^{-1}\g_0[t^{-1}])$. Thus its weight spaces $V_d$ and the action of $u(0)$ for $u\in\gl_n\oplus\C\Etr$ are independent of $\psi$.

By \cite[\S2]{KW} (see also \cite[\S5]{Gen17}), $\W^k$ is the kernel of the differential $d_k:C^0_+\to C^1_+$ of a complex with $C^0_+=V^{\tau_k}(\g_{\le0})$, and $\mu$ is the restriction of the projection $p:V^{\tau_k}(\g_{\le0})\to V^{\tau_k}(\g_0)$. In the bases of the complex given by products of generator modes on the vacuum, the spaces $C^0_+$, $C^1_+$ and the map $p$ are independent of $k$, whereas the matrix entries of $d_k$ are polynomial in $k$.

By Lemma~\ref{lem:gens}, $\dim\W^k_d$ does not depend on $k$. Hence $(\ker d_k)_d$ is an algebraic subbundle of a trivial bundle over $\C\setminus\{-N\}$. By (M1), $p$ is injective on each fibre, so $U_k:=\mu(\W^k)_m$ is again an algebraic subbundle.

The set of $k$ with $P^{(m)}_b\in U_k$ is therefore Zariski closed. By Proposition~\ref{prop:explicit} it is cofinite, hence it is everything. Finally, by Lemma~\ref{lem:gens}(ii) and (M1), the vectors in $U_k$ of the $\gl_n$-weight of $G^-_b$ form the line $\C\mu(G^-_b)$, and $P^{(m)}_b$ is a non-zero vector in it.
\end{proof}

\begin{proof}[Proof of Theorem~\ref{thm:A}]
By (M4) and Lemma~\ref{lem:closed} we may normalise $G^\pm$ so that $\mu(G^+_a)=E_{a*}$ and $\mu(G^-_b)=P^{(m)}_b$. Since $\mu$ is an injective vertex algebra homomorphism, Lemma~\ref{lem:top} gives
\[
\lambda_{m,n}(k)\vac=\mu\bigl((G^+_a)_{(m)}G^-_a\bigr)=(E_{a*})_{(m)}P^{(m)}_a=\pi_m\vac .\qedhere
\]
\end{proof}

\begin{remark}
In this normalisation $\lambda_{m,n}$ is a polynomial of degree $m$ in $k$, with leading coefficient $m!$. For $\psi\notin\Ex_{m,n}$ the conclusion of Theorem~\ref{thm:A} follows from Proposition~\ref{prop:explicit} alone, without Lemma~\ref{lem:closed}.
\end{remark}

The rest of this section is dedicated to the proofs of Theorems~\ref{thm:B}, \ref{thm:C} and Corollary~\ref{cor:D}.
\begin{proposition}\label{prop:conformal}
Let $k\in\{k^{(1)}_{m,n},\dots,k^{(4)}_{m,n}\}$ be a conformal level \cite[Thm.~5.2]{AMP23}. Then $k$ is collapsing if and only if $\W^k[\ne0]\subset M$.
\end{proposition}

\begin{proof}
One implication is Lemma~\ref{lem:reduction}(c). Conversely, assume $\W^k[\ne0]\subset M$. Then the fields $G^\pm_i$ of \cite[Thm.~5.1]{AMP23} vanish in $\W_k$, since $H_{(0)}G_i^\pm=\pm G_i^\pm$. So $\W_k$ is strongly generated by the images of $\gn$, of the Virasoro vector $L$ of \cite{AMP23} and of $W_3,\dots,W_m$ (notation of \cite[Thm.~5.1]{AMP23}).

Since $k$ is a conformal level, $L=L^{\gn}$ in $\W_k$. The proof of \cite[Thm.~3.2]{AMP23} applies verbatim to $\W_k$: in a minimal set of strong generators of the form $\gn\oplus\bigoplus_{i\in K}\pi(S_i)$ one must have $C_i=\Delta_i$ for $i\in K$. But the $W_i$ span trivial $\gn$-modules, so $C_i=0\ne i=\Delta_i$. Hence $K=\emptyset$ and $\W_k=\mathcal V(\gn)$.
\end{proof}

\begin{proof}[Proof of Theorem~\ref{thm:B}]
Let $\psi_0=\frac{m+n}{m+1}$, the value of $\psi$ at $k=k^{(1)}_{m,n}$. Then $\psi_0-1=\frac{n-1}{m+1}$ and
\[
j(\psi_0-1)-n=\frac{j(n-1)-n(m+1)}{m+1}<0\qquad(1\le j\le m),
\]
because $j(n-1)\le m(n-1)<n(m+1)$. Moreover $\psi_0\notin\Ex_{m,n}$. Indeed, for $2\le j\le m$:
\begin{itemize}
\item $j(m+n)-(m+1)(j+n-1)=(n-1)(j-m-1)\ne0$, so $\psi_0\ne\frac{j+n-1}{j}$;
\item $\psi_0=\frac{j+n}{j-1}$ would mean $j(n-1)=m(n+1)+2n$, which is impossible since $j(n-1)\le m(n-1)$.
\end{itemize}
By Proposition~\ref{prop:explicit}, (M4) and Lemma~\ref{lem:top},
\[
\lambda_{m,n}(k^{(1)}_{m,n})\doteq\pi_m(\psi_0)=(m+1)^{-m}\prod_{j=1}^m\bigl(j(n-1)-n(m+1)\bigr)\ne0 .
\]
By Lemma~\ref{lem:reduction}(c) (or by Lemma~\ref{lem:noncollapsing}, applied to $u=G^+_a$ and $v=G^-_a$), $k^{(1)}_{m,n}$ is not collapsing. Note that this argument only uses Proposition~\ref{prop:explicit}, not Lemma~\ref{lem:closed}.
\end{proof}

\begin{proof}[Proof of Theorem~\ref{thm:C}]
(b)$\Rightarrow$(a) is trivial, (a)$\Rightarrow$(c) is Lemma~\ref{lem:reduction}(b), and (c)$\Rightarrow$(d) is Theorem~\ref{thm:A}.

(d)$\Rightarrow$(b). Let $\psi=\frac{n+j}{j}$ with $1\le j\le m$. Consider the hook-type algebras
\[
\W^{(i)}:=\W^{\psi-i-n}(\gl_{i+n},f_{i,n}),\qquad j\le i\le m,
\]
all at the same $\psi$. The level of $\W^{(j)}$ is $\psi-j-n=-\frac{(j-1)(j+n)}{j}=k^{(4)}_{j,n}$. This level is collapsing: for $j\ge2$ by \cite[Thm.~6.2(2)]{AMP23}, and for $j=1$ because $\W^{(1)}=V^{0}(\sli_{n+1})\otimes\Mh$, whose simple quotient is $\Mh$. Hence $\W^{(j)}[\ne0]$ lies in the maximal ideal by Lemma~\ref{lem:reduction}(c). Applying Lemma~\ref{lem:propagation} successively to $\W^{(j+1)},\dots,\W^{(m)}=\W^k$ gives (b).

Finally, (b)$\Leftrightarrow$(e) at conformal levels is Proposition~\ref{prop:conformal}.
\end{proof}

\begin{proof}[Proof of Corollary~\ref{cor:D}]
(1) At $k^{(2)}_{m,n}$ one has $\psi=\frac{N+1}{m}=1+\frac{n+1}m$. This equals $1+\frac nj$ for some $1\le j\le m$ if and only if $j=\frac{mn}{n+1}\in\Z$, i.e.\ if and only if $(n+1)\mid m$, since $\gcd(n,n+1)=1$. Apply Theorem~\ref{thm:C}.

(2) At $k^{(3)}_{m,n}$ one has $\psi=\frac{N-1}{m-1}=\frac{n+(m-1)}{m-1}\in Z_{m,n}$, and at $k^{(4)}_{m,n}$ one has $\psi=\frac{N}{m}\in Z_{m,n}$. Apply Theorem~\ref{thm:C}.
\end{proof}

\begin{remark}[The super case]\label{rem:super}
{
Let $m,n\ge1$, $m\ne n$, and let $f\in\sli(m|n)$ be of type $(m|1^n)$.
Put $\psi=k+h^\vee=k+m-n$. For $m>1$ one has $\gn\cong\gl_n$,
and the generators $G^\pm_a$ are odd \cite{KW}.
At non-critical levels we expect the coefficient of the vacuum in
$(G^+_a)_{(m)}G^-_b$ to be $\lambda_{m|n}(k)\delta_{ab}$, where
\[
 \lambda_{m|n}(k)\doteq\prod_{j=1}^m\bigl(j(\psi-1)+n\bigr).
\]
We also expect the equivalences of Theorem~\ref{thm:C} to hold with
$Z_{m,n}$ replaced by $\{(j-n)/j:1\le j\le m,\ j\ne n\}$,
with condition~(e) included at conformal levels. The value $j=n$ gives
the critical level when it occurs. The Miura map is injective \cite{Nak},
and its image at generic levels is described by screening operators \cite{Gen17}.
To apply the induction of this section one would also need a superalgebra
analogue of Theorem~\ref{thm:genra} for the successive hooks at the levels in
question. The parabolic induction in \cite{Gen20} is proved for ordinary Lie algebras.

For $m=1$ the product is $k$, as follows from the affine pairing for
$V^k(\sli(1|n))$. For $m=2$ it is $2(k+1)(k+h^\vee/2)$, in agreement
with the minimal $\W$-superalgebra polynomial of \cite{AKMPP18} up to normalisation.
For $n=1$ the proposed non-critical zeros $(j-1)/j$, $2\le j\le m$,
are the reciprocals of the shifted levels in Remark~\ref{rem:consistency}(i)
for the subregular $\W$-algebra of $\sli_m$, in agreement with the
Feigin--Semikhatov duality \cite{FS,CGN}.}
\end{remark}

\section{Rectangular \texorpdfstring{$\W$}{W}-algebras at the conformal level \texorpdfstring{$k^{[2]}_{2,q}$}{k(2)}}\label{sec:rect}

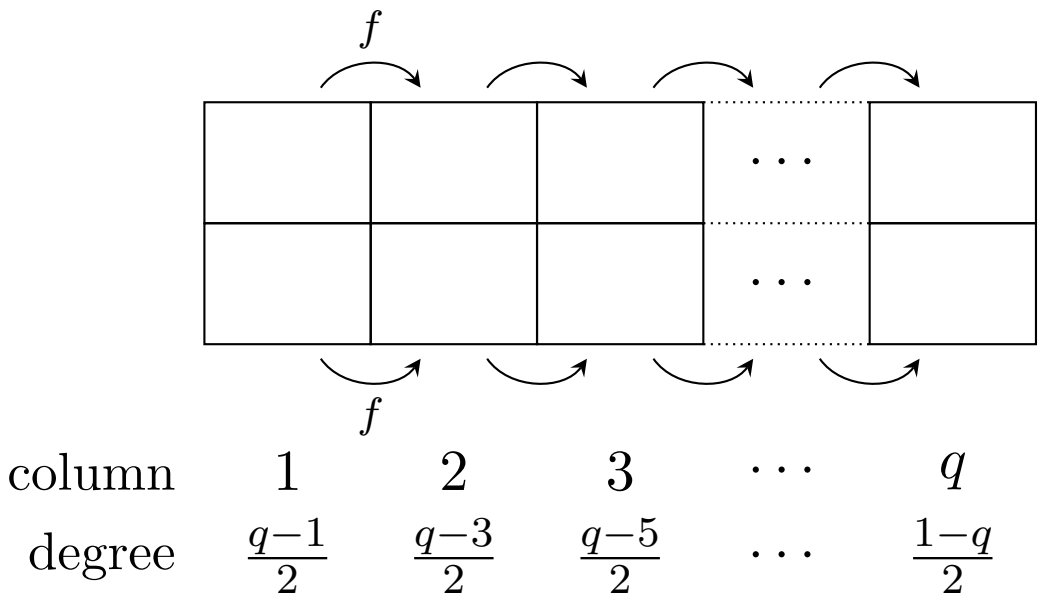
\begin{figure}[ht]
\centering
\begin{tikzpicture}[x=1.1cm,y=0.8cm,>=stealth]
  \foreach \i in {0,1,2,4} \foreach \j in {0,1}
    \draw (\i-0.5,\j-0.5) rectangle (\i+0.5,\j+0.5);
  \draw[densely dotted] (2.5,1.5) -- (3.5,1.5) (2.5,0.5) -- (3.5,0.5) (2.5,-0.5) -- (3.5,-0.5);
  \node at (3,1) {$\cdots$};
  \node at (3,0) {$\cdots$};
  \draw[->] (0.2,1.62) to[bend left=55] node[above=-1pt] {$\scriptstyle f$} (0.8,1.62);
  \foreach \i in {1,2,3} \draw[->] (\i+0.2,1.62) to[bend left=55] (\i+0.8,1.62);
  \draw[->] (0.2,-0.62) to[bend right=55] node[below=-1pt] {$\scriptstyle f$} (0.8,-0.62);
  \foreach \i in {1,2,3} \draw[->] (\i+0.2,-0.62) to[bend right=55] (\i+0.8,-0.62);
  \foreach \i/\lab in {0/{1},1/{2},2/{3},3/{\cdots},4/{q}}
    \node at (\i,-1.55) {$\lab$};
  \foreach \i/\lab in {0/{\tfrac{q-1}{2}},1/{\tfrac{q-3}{2}},2/{\tfrac{q-5}{2}},3/{\cdots},4/{\tfrac{1-q}{2}}}
    \node at (\i,-2.25) {$\lab$};
  \node[anchor=east] at (-0.55,-1.55) {\small column};
  \node[anchor=east] at (-0.55,-2.25) {\small degree};
\end{tikzpicture}
\caption{The pyramid of $f_{[2,q]}$, the action of $f$ and the grading (cf.\ Figure~\ref{fig:pyramid}).}\label{fig:rectangle}
\end{figure}

Throughout this section, $q\ge2$,
\[
k_q:=-\frac{2q^2-2q+1}{q}=-2q+2-\frac1q,\qquad \psi:=k_q+2q=\frac{2q-1}{q},
\]
and $f=f_{[2,q]}\in\sli_{2q}$ has two Jordan blocks of size $q$. Its Dynkin grading is even: it is the good grading attached to the rectangular pyramid of Figure~\ref{fig:rectangle}, which has $q$ columns of height two. Hence $\g_0\cong\mathfrak s(\gl_2^{\oplus q})$, the $s$-th copy of $\gl_2$ acting on the $s$-th column, and $\gn\cong\sli_2$.

\noindent We set
\[
\W^q:=\W^{k_q}(\sli_{2q},f_{[2,q]}),\qquad \W_q:=\W_{k_q}(\sli_{2q},f_{[2,q]}),
\]
and we let $L$ denote the conformal vector of $\W^q$ (and its image in $\W_q$). By \cite[\S10]{AMP23} its central charge is $C(k_q)=-3$, and $k_q$ is a conformal level.

We use the standard basis $e,h,f$ of $\sli_2$ and the trace form $(\xi|\eta)=\tr(\xi \eta)$, so that $(e|f)=1$ and $(h|h)=2$.

Let $\Hc_{q-1}$ be the Heisenberg vertex algebra generated by fields $u_1,\dots,u_q$ satisfying
\[
\sum_{s=1}^qu_s=0,\qquad [{u_r}_\lambda u_s]=\frac{2(2q-1)}{q}\Bigl(\delta_{rs}-\frac1q\Bigr)\lambda ,
\]
and set
\[
\Ac_q=\bigl(V^{-1/q}(\sli_2)\bigr)^{\otimes q}\otimes\Hc_{q-1}.
\]
For $1\le s\le q$ denote by $e_s,h_s,f_s$ the generators of the $s$-th copy of $V^{-1/q}(\sli_2)$, so that
\[
[{h_r}_\lambda h_s]=-\frac{2\delta_{rs}}{q}\lambda,\qquad [{h_r}_\lambda e_s]=2\delta_{rs}e_s,\qquad [{h_r}_\lambda f_s]=-2\delta_{rs}f_s,\qquad [{e_r}_\lambda f_s]=\delta_{rs}\Bigl(h_s-\frac{\lambda}{q}\Bigr).
\]
This is the vertex algebra $V^{\tau_{k_q}}(\g_0)$ of the Miura map: by the analogue of \eqref{eq:tau} for this pyramid, the $\sli_2$-level of each column is $\psi-2=-\frac1q$, and $u_s$ is the traceless part of the identity matrix of the $s$-th column, for which $\tau_{k_q}$ gives the bracket above. Define
\[
A_s=\begin{pmatrix}\frac12(u_s+h_s)&f_s\\ e_s&\frac12(u_s-h_s)\end{pmatrix},\qquad 1\le s\le q,
\]
and let $\cD:=-\frac1q\partial$. We expand products of matrix differential operators using $\cD a=a\cD-\frac1q\partial a$.

\begin{lemma}\label{lem:AM}
There is an injective vertex algebra homomorphism $\mu_q:\W^q\to\Ac_q$, preserving conformal weights, and there are elements $W^{(1)}_{ij},W^{(2)}_{ij}\in\W^q$, $1\le i,j\le 2$, of conformal weights $1$ and $2$, with $W^{(1)}_{11}+W^{(1)}_{22}=0$, such that, writing $W^{(r)}=(W^{(r)}_{ij})$,
\begin{equation}\label{eq:r-miura}
\mu_q(W^{(1)})=\sum_{s=1}^qA_s,\qquad \mu_q(W^{(2)})=\sum_{r<s}\no{A_rA_s}-\frac1q\sum_{s=1}^q(s-1)\,\partial A_s ,
\end{equation}
where $\no{A_rA_s}$ denotes the matrix product with normally ordered entries. Moreover, $\W^q$ is freely generated by $W^{(1)}_{21}$, $W^{(1)}_{11}-W^{(1)}_{22}$, $W^{(1)}_{12}$, the $W^{(2)}_{ij}$, and homogeneous elements of conformal weights $3,\dots,q$; for each $r\in\{3,\dots,q\}$, those of weight $r$ span a copy of the adjoint and a copy of the trivial representation of $\gn\cong\sli_2$.
\end{lemma}

\begin{proof}
Arakawa and Molev \cite[Thm.~3.1, Cor.~3.2]{AM} work with $\W^k(\gl_{2q},f)$, realised through the Miura map in $V^{\tau}(\tilde\g_0)$, $\tilde\g_0=\gl_2^{\oplus q}$. With $\alpha=k+2q-2=\psi-2$, the coefficients $\widetilde W^{(r)}_{ij}$ of
\[
(\alpha\partial+X_1)\cdots(\alpha\partial+X_q)=\sum_{r=0}^q\widetilde W^{(r)}(\alpha\partial)^{q-r}
\]
lie in the image of the Miura map and freely generate $\W^k(\gl_{2q},f)$. Here $X_s$ is the transpose of the matrix of generators of the $s$-th copy of $\gl_2$, and for $k=k_q$ we have $\alpha\partial=\cD$. The form $B_k$ of Section~\ref{sec:hook} gives $\W^k(\gl_{2q},f)\cong\W^q\otimes\Mh$ and $V^{\tau}(\tilde\g_0)\cong\Ac_q\otimes\Mh$, compatibly with the Miura maps, where $\Mh$ is generated by the image $c$ of $\one_{2q}$. One has $X_s=A_s+\frac1{2q}c\,I_2$, and $c$ has trivial $\lambda$-brackets with all entries of all $A_s$.

We only need the coefficients with $r\le2$. In these, the normal ordering convention of \cite{AM} plays no role, because entries of different columns have central $\lambda$-brackets. Expanding the product to second order gives
\[
\widetilde W^{(1)}=\sum_sA_s+\frac c2\,I_2,\qquad
\widetilde W^{(2)}=\sum_{r<s}\no{A_rA_s}-\frac1q\sum_s(s-1)\,\partial A_s+\frac{q-1}{2q}\,\no{c\,\widetilde W^{(1)}}+p(c)\,I_2,
\]
where $p(c)$ is a differential polynomial in $c$. Hence the right-hand sides of \eqref{eq:r-miura} lie in the image of $\W^k(\gl_{2q},f)$. Since they commute with $c$, they lie in the image of $\W^q$, and this defines the $W^{(r)}_{ij}$. {For injectivity of the Miura map we use \cite[Lemma~5.3]{Gen17}, which extends the argument for a principal nilpotent element in \cite[\S5.9]{Ara}.} It preserves conformal weights, because the image of the conformal vector is $L^\sug+\partial y$ with $y$ central in $\g_0$ \cite[Cor.~3.1]{KW22} (cf.\ \eqref{eq:L-generators}).

Since the $\widetilde W^{(r)}_{ij}$ are free generators, the same formulas show that no non-trivial linear combination of the $W^{(2)}_{ij}$ is a normally ordered polynomial in the traceless combinations of the $W^{(1)}_{ij}$. By \cite[Thm.~4.1]{KW}, in the $\gn$-equivariant form of \cite[Thm.~4.1]{AMP23}, $\W^q$ is freely generated by fields of conformal weights $1,\dots,q$, those of weight $r$ spanning a $\gn$-module isomorphic to $\g^f\cap\g_{1-r}$. This is the adjoint representation of $\sli_2$ for $r=1$, and a copy of $\gl_2$, that is, the adjoint plus the trivial representation, for $2\le r\le q$. The generators of weight one are the traceless combinations of the $W^{(1)}_{ij}$, and by the above we may take those of weight two to be the $W^{(2)}_{ij}$.
\end{proof}

For a $2\times2$ matrix $W$ we write $W=\frac12\tr(W)I_2+W^e\,\pi(f)+W^h\,\pi(\tfrac h2)+W^f\,\pi(e)$, where $\pi$ is the defining representation of $\sli_2$. That is,
\[
W^e=W_{21},\qquad W^h=W_{11}-W_{22},\qquad W^f=W_{12},
\]
and we extend $\xi\mapsto W^\xi$ linearly to $\sli_2$. For $\xi\in\sli_2$ put
\begin{equation}\label{eq:r-gens}
J^\xi:=W^{(1),\xi},\qquad G^\xi:=W^{(2),\xi}+\frac{q-1}{2q}\,\partial J^\xi,
\end{equation}
and $J^+=J^e$, $J^0=J^h$, $J^-=J^f$, $G^+=G^e$, $G^0=G^h$, $G^-=G^f$. Then $\mu_q(J^+)=\sum_se_s$, $\mu_q(J^0)=\sum_sh_s$, $\mu_q(J^-)=\sum_sf_s$, and these three fields generate $V^{-1}(\sli_2)$, which is simple \cite{GK}. With $d_s:=\frac{q+1-2s}{2q}$, Lemma~\ref{lem:AM} gives (and similarly for $G^0$)
\begin{equation}\label{eq:r-Gexplicit}
\begin{aligned}
\mu_q(G^+)&=\frac12\sum_{r<s}\bigl(\no{e_rh_s}-\no{h_re_s}+\no{e_ru_s}+\no{u_re_s}\bigr)+\sum_{s=1}^qd_s\,\partial e_s,\\
\mu_q(G^-)&=\frac12\sum_{r<s}\bigl(\no{h_rf_s}-\no{f_rh_s}+\no{u_rf_s}+\no{f_ru_s}\bigr)+\sum_{s=1}^qd_s\,\partial f_s.
\end{aligned}
\end{equation}
Let
\[
L^\Sug:=\frac14\no{J^0J^0}+\no{J^+J^-}-\frac12\partial J^0
\]
be the Sugawara vector of $V^{-1}(\sli_2)$. The conformal vector of $\W^q$ is
\begin{equation}\label{eq:r-L}
L=\frac{q}{2q-1}\Bigl(L^\Sug-W^{(2)}_{11}-W^{(2)}_{22}\Bigr).
\end{equation}
Indeed, by \cite[Cor.~3.1]{KW22} the image of the conformal vector under $\mu_q$ is $L^{\sug}+\partial y$, where $L^\sug$ is the Sugawara vector of $\Ac_q=V^{\tau_{k_q}}(\g_0)$ and $\partial y=-\frac1{2q-1}\sum_s\bigl(\frac{q+1}2-s\bigr)\partial u_s$ (cf.\ (M3); here $1-\frac2\psi=-\frac1{2q-1}$), and one checks that this coincides with $\mu_q$ of the right-hand side of \eqref{eq:r-L}.

\begin{lemma}\label{lem:r-prim}
For $\xi,\eta\in\sli_2$:
\begin{enumerate}[(1)]
\item $J^\eta_{(0)}J^\xi=J^{[\eta,\xi]}$, $J^\eta_{(1)}J^\xi=-(\eta|\xi)\vac$, and $J^\eta_{(0)}G^\xi=G^{[\eta,\xi]}$; more generally $J^\eta_{(0)}W^{(2),\xi}=W^{(2),[\eta,\xi]}$ and $J^\eta_{(0)}\tr W^{(2)}=0$.
\item $G^\xi$ is affine primary and primary of conformal weight two for $L$.
\item $G^\xi_{(3)}G^\eta=-a_q\,(\xi|\eta)\vac$, where $a_q:=\frac{(q-1)^2}{q^2}$.
\end{enumerate}
\end{lemma}

\begin{proof}
(1) The first two identities hold because $q$ copies of $V^{-1/q}(\sli_2)$ give level $-1$. Let $\{\xi_i\}$ and $\{\xi^i\}$ be dual bases of $\sli_2$. Then $A_s=\frac12u_s\,I_2+\sum_i(\xi_i)_s\,\pi(\xi^i)$, and the invariance of $\sum_i\xi_i\otimes \xi^i$ gives $J^\eta_{(0)}A_s=-[\pi(\eta),A_s]$. Since $J^\eta_{(0)}$ is a derivation of all products commuting with $\partial$, \eqref{eq:r-miura} gives $J^\eta_{(0)}\mu_q(W^{(r)})=-[\pi(\eta),\mu_q(W^{(r)})]$ for $r=1,2$, which is equivalent to the remaining claims.

(2) By weight and (1), $J^\eta_{(1)}G^\xi\in(\W^q)_1=\operatorname{span}\{J^\zeta\}$ depends $\sli_2$-equivariantly on $\eta\otimes \xi$, so $J^\eta_{(1)}G^\xi=\nu J^{[\eta,\xi]}$ for some $\nu\in\C$. We compute $J^0_{(1)}G^+$ using \eqref{eq:wick} and \eqref{eq:r-Gexplicit}. For $r<s$ and any $t$ we have $h_{t(1)}\no{e_rh_s}=-\frac2q\delta_{ts}e_r$, $h_{t(1)}\no{h_re_s}=-\frac2q\delta_{tr}e_s$ and $h_{t(1)}\no{e_ru_s}=h_{t(1)}\no{u_re_s}=0$, while $h_{t(1)}\partial e_s=2\delta_{ts}e_s$. Hence
\[
\mu_q(J^0_{(1)}G^+)=\frac1q\sum_{r<s}(e_s-e_r)+2\sum_sd_se_s=\frac1q\sum_s\bigl((2s-1-q)+(q+1-2s)\bigr)e_s=0 ,
\]
so $\nu=0$. Similarly $J^\eta_{(2)}G^\xi=\nu'(\eta|\xi)\vac$, $L_{(2)}G^\xi=\nu''J^\xi$ and $L_{(3)}G^\xi=0$ by equivariance. Applying $[J^\zeta_{(1)},J^\eta_{(1)}]=J^{[\zeta,\eta]}_{(2)}$ to $G^\xi$ gives $\nu'=-2\nu$. Applying $[L_{(2)},J^\eta_{(1)}]=-J^\eta_{(2)}$, which holds because $J^\eta$ is primary of weight one, gives $\nu''=-\nu'$. Hence all three vanish. The remaining products vanish by weight, and $L_{(1)}G^\xi=2G^\xi$, $L_{(0)}G^\xi=\partial G^\xi$ because $G^\xi$ has conformal weight two (Lemma~\ref{lem:AM}).

(3) By (1), $(\xi,\eta)\mapsto G^\xi_{(3)}G^\eta$ is an invariant bilinear form on $\sli_2$, so it suffices to show $G^+_{(3)}G^-=-a_q\vac$. Write $\mu_q(G^\pm)=Q^\pm+R^\pm$, where $R^+=\sum_sd_s\partial e_s$ and $R^-=\sum_sd_s\partial f_s$ are the linear parts in \eqref{eq:r-Gexplicit}. The only non-zero $(1)$-products of the weight-one fields occurring here are
\[
e_{r(1)}f_s=-\tfrac1q\delta_{rs},\qquad h_{r(1)}h_s=-\tfrac2q\delta_{rs},\qquad u_{r(1)}u_s=\gamma\bigl(\delta_{rs}-\tfrac1q\bigr),\quad \gamma:=\tfrac{2(2q-1)}{q},
\]
and $(0)$-products between fields belonging to different columns vanish. Using \eqref{eq:wick} one finds that, for the quadratic terms $\no{ab}$ of $Q^+$ and $\no{cd}$ of $Q^-$ (where $a,b$, resp.\ $c,d$, belong to different columns),
\[
\no{ab}_{(3)}\no{cd}=(a_{(1)}c)(b_{(1)}d)+(a_{(1)}d)(b_{(1)}c),
\]
and that $Q^+_{(3)}R^-=R^+_{(3)}Q^-=0$. Summing over the terms of $Q^\pm$, the contributions of $\no{e_rh_s}$, $\no{h_re_s}$ together give $-\frac{4}{q^2}\binom q2$, and those of $\no{e_ru_s}$, $\no{u_re_s}$ together give
\[
\frac{2\gamma}{q^2}\binom q3-\frac{2\gamma}{q}\sum_{s=1}^q\Bigl((s-1)-\frac{(s-1)^2}{q}\Bigr)=\frac{2\gamma}{q^2}\binom q3-\frac{\gamma(q^2-1)}{3q}.
\]
With the overall factor $\frac14$ this yields $Q^+_{(3)}Q^-=-\frac{(q-1)(3q-1)}{2q^2}$. Moreover $(\partial e_s)_{(3)}\partial f_s=-6\,e_{s(1)}f_s=\frac6q$, so $R^+_{(3)}R^-=\frac6q\sum_sd_s^2=\frac{q^2-1}{2q^2}$. Adding up,
\[
G^+_{(3)}G^-=\frac{q^2-1}{2q^2}-\frac{(q-1)(3q-1)}{2q^2}=-\frac{(q-1)^2}{q^2}.\qedhere
\]
\end{proof}

\begin{proof}[Proof of Theorem~\ref{thm:E}(1)]
By Lemma~\ref{lem:r-prim}(2),(3), $u=G^+$ is affine primary of conformal weight two and $u_{(3)}G^-=-a_q\vac\ne0$ for $q\ge2$. Apply Lemma~\ref{lem:noncollapsing}.
\end{proof}

Put
\[
\tG^\xi:=\frac{q}{q-1}\,G^\xi\qquad(\xi\in\sli_2),
\]
so that, by Lemma~\ref{lem:r-prim}(3), $\tG^\xi_{(3)}\tG^\eta=-(\xi|\eta)\vac$ for every $q$. We use the following two results of \cite{AMP23}.
\begin{enumerate}[(R1)]
\item $k_q$ is a conformal level \cite[\S10]{AMP23}: in $\W_q$ we have $L=L^\Sug$, and the central charge is $-3$, which is the central charge of $V^{-1}(\sli_2)$.
\item $\W_q$ is strongly generated by the images of $J^\xi$ and $G^\xi$, $\xi\in\sli_2$. This follows from \cite[Thm.~3.2]{AMP23}, as in the proof of \cite[Thm.~10.2]{AMP23}. By Lemma~\ref{lem:AM}, for each $r\ge2$ the free generators of weight $r$ span a copy of the adjoint representation and a copy of the trivial representation of $\sli_2$; for $r=2$ they are the components of $W^{(2)}$. Replacing the trivial component for $r=2$ by $L-L^\Sug$, we obtain a strong generating set of $\W^q$ of the form required in \cite[Thm.~3.2]{AMP23}. At level $-1$ the Sugawara conformal weights of the adjoint and trivial representations are $C=2$ and $C=0$. Hence $C\ne r$, except for the adjoint representation with $r=2$, which is spanned by the $G^\xi$.
\end{enumerate}
Since $V^{-1}(\sli_2)$ is simple \cite{GK}, the fields $J^\xi$ generate a copy of $V^{-1}(\sli_2)$ inside $\W_q$, which we denote by the same symbol. We use (R1) freely, writing $L$ for $L^\Sug$ in $\W_q$.

\begin{proposition}\label{prop:r-ward}
In $\W_q$, for $\xi,\eta\in\sli_2$,
\begin{gather*}
\tG^\xi_{(3)}\tG^\eta=-(\xi|\eta)\vac,\qquad \tG^\xi_{(2)}\tG^\eta=J^{[\xi,\eta]},\\
\tG^\xi_{(1)}\tG^\eta=(\xi|\eta)L+\frac12\no{J^\xi J^\eta}+\frac14\partial J^{[\xi,\eta]}.
\end{gather*}
\end{proposition}

\begin{proof}
By (R2), $(\W_q)_1=\operatorname{span}\{J^\zeta\}$ and $(\W_q)_2=U+\operatorname{span}\{\tG^\zeta\}$, where $U=V^{-1}(\sli_2)_2$ is spanned by the $\partial J^\zeta$ and $\no{J^\zeta J^{\zeta'}}$. The $\tG^\zeta$ are non-zero in $\W_q$, because $\tG^e_{(3)}\tG^f=-\vac$. They span a copy of the adjoint representation that meets $U$ trivially: otherwise, by irreducibility, the $\tG^\zeta$ would be non-zero affine primary vectors of positive weight in the simple affine vertex algebra $V^{-1}(\sli_2)$, which is impossible (see the proof of Lemma~\ref{lem:noncollapsing}).

The first identity is Lemma~\ref{lem:r-prim}(3). By equivariance $\tG^\xi_{(2)}\tG^\eta=\nu J^{[\xi,\eta]}$. Applying $J^\zeta_{(1)}$ and using $[J^\zeta_{(1)},\tG^\xi_{(2)}]=\tG^{[\zeta,\xi]}_{(3)}$ we get $-\nu([\zeta,\xi]|\eta)=-([\zeta,\xi]|\eta)$, so $\nu=1$.

By \eqref{eq:skew}, $\tG^\eta_{(1)}\tG^\xi=\tG^\xi_{(1)}\tG^\eta-\partial J^{[\xi,\eta]}$. Hence $\Sigma^{\xi \eta}:=\tG^\xi_{(1)}\tG^\eta-\frac12\partial J^{[\xi,\eta]}$ is symmetric in $\xi,\eta$ and depends equivariantly on $\xi \eta\in S^2(\sli_2)$. Since $S^2(\sli_2)$ is the sum of the trivial representation and the five-dimensional one, and contains no adjoint representation, $\Sigma^{\xi \eta}$ lies in the corresponding isotypic components of $(\W_q)_2$. These are contained in $U$, and are spanned by $L$ and by the five-dimensional component of the symmetric products $\{J^\xi J^\eta\}:=\frac12(\no{J^\xi J^\eta}+\no{J^\eta J^\xi})$. By Schur's lemma,
\[
\Sigma^{\xi \eta}=\beta\,(\xi|\eta)L+\gamma\,\{J^\xi J^\eta\}
\]
for some $\beta,\gamma\in\C$. We apply $L_{(3)}$ and $J^\zeta_{(1)}$ to determine $\beta$ and $\gamma$.
\begin{itemize}
\item Since $\tG^\xi$ is primary of weight two, $L_{(3)}\tG^\xi_{(1)}\tG^\eta=\sum_j\binom3j(L_{(j)}\tG^\xi)_{(4-j)}\tG^\eta=2\tG^\xi_{(3)}\tG^\eta=-2(\xi|\eta)\vac$, while $L_{(3)}\partial J^\zeta=0$, $L_{(3)}L=-\frac32\vac$ and $L_{(3)}\{J^\xi J^\eta\}=J^\xi_{(1)}J^\eta=-(\xi|\eta)\vac$. Hence $\frac32\beta+\gamma=2$.
\item By \eqref{eq:wick}, $J^\zeta_{(1)}\{J^\xi J^\eta\}=\frac12\bigl(J^{[[\zeta,\xi],\eta]}+J^{[[\zeta,\eta],\xi]}\bigr)-(\zeta|\xi)J^\eta-(\zeta|\eta)J^\xi$, $J^\zeta_{(1)}L=J^\zeta$ and $J^\zeta_{(1)}\partial J^{\zeta'}=J^{[\zeta,\zeta']}$. On the other hand $J^\zeta_{(1)}\tG^\xi_{(1)}\tG^\eta=\tG^{[\zeta,\xi]}_{(2)}\tG^\eta=J^{[[\zeta,\xi],\eta]}$. For $\zeta=e$, $\xi=\eta=f$ we get $-2J^f=-4\gamma J^f$, so $\gamma=\frac12$.
\end{itemize}
Thus $\beta=1$, $\gamma=\frac12$, and $\tG^\xi_{(1)}\tG^\eta=(\xi|\eta)L+\frac12\{J^\xi J^\eta\}+\frac12\partial J^{[\xi,\eta]}$, which is the claim because $\{J^\xi J^\eta\}=\no{J^\xi J^\eta}-\frac12\partial J^{[\xi,\eta]}$.
\end{proof}

For $\xi,\eta\in\sli_2$ and $n\ge1$ denote by $P^{\xi \eta}_n\in V^{-1}(\sli_2)$ the right-hand sides of Proposition~\ref{prop:r-ward}, with $L=L^\Sug$ (and $P^{\xi \eta}_n=0$ for $n\ge4$). Define $P^{\xi \eta}_0\in V^{-1}(\sli_2)$ by
\begin{align*}
P^{ef}_0&=-\frac32\partial L+3\no{J^0L}-\frac34\partial^2J^0+2\no{J^0\partial J^0}+\partial(\no{J^+J^-})\\
&\qquad+\frac52\no{(\partial J^+)J^-}-\frac12\no{J^0J^0J^0}-2\no{J^0J^+J^-},\\
P^{eh}_0&=-6\no{J^+L}+\no{J^+J^0J^0}+4\no{J^+J^+J^-}-2\no{J^+\partial J^0}\\
&\qquad+\frac12\partial^2J^++\frac32\no{(\partial J^+)J^0}-\no{(\partial J^0)J^+},\\
P^{hf}_0&=-6\no{J^-L}+\no{J^-J^0J^0}+4\no{J^-J^+J^-}-2\no{J^-\partial J^0}\\
&\qquad+\frac12\partial^2J^--\no{(\partial J^-)J^0}+\frac32\no{(\partial J^0)J^-},
\end{align*}
by $P^{\xi \xi}_0=\frac12\partial P^{\xi \xi}_1$ for $\xi\in\{e,h,f\}$, i.e.
\[
P^{hh}_0=\partial L+\frac14\partial(\no{J^0J^0}),\qquad P^{ee}_0=\frac14\partial(\no{J^+J^+}),\qquad P^{ff}_0=\frac14\partial(\no{J^-J^-}),
\]
by $P^{\eta \xi}_0=-P^{\xi \eta}_0+\partial P^{\xi \eta}_1-\frac12\partial^2P^{\xi \eta}_2+\frac16\partial^3P^{\xi \eta}_3$ for the remaining pairs, and by linearity. Here $L=L^\Sug$.

\begin{proposition}\label{prop:r-zero}
In $\W_q$ one has $\tG^\xi_{(0)}\tG^\eta=P^{\xi \eta}_0$ for all $\xi,\eta\in\sli_2$.
\end{proposition}

\begin{proof}
In $V^{-1}(\sli_2)$ we have $J^\zeta_{(n)}P^{\xi\eta}_0=P^{[\zeta,\xi]\,\eta}_n$ for $\zeta,\xi,\eta\in\sli_2$ and $n\ge1$.
For $n\ge4$ both sides vanish by weight. For $1\le n\le3$, substituting the displayed formulas for $P^{\xi\eta}_0$ into \eqref{eq:wick} and \eqref{eq:skew} gives the identity for $\zeta,\xi,\eta\in\{e,h,f\}$. Trilinearity gives the assertion for $\sli_2$.

Let $q\ge2$ and $Z:=\tG^\xi_{(0)}\tG^\eta-P^{\xi\eta}_0\in\W_q$, a vector of conformal weight three. Let $n\ge1$. Since $\tG^\xi$ and $\tG^\eta$ are affine primary, the commutator formula and Lemma~\ref{lem:r-prim}(1) give
\[
J^\zeta_{(n)}\tG^\xi_{(0)}\tG^\eta=\bigl(J^\zeta_{(0)}\tG^\xi\bigr)_{(n)}\tG^\eta=\tG^{[\zeta,\xi]}_{(n)}\tG^\eta ,
\]
which equals $P^{[\zeta,\xi]\,\eta}_n$ by Proposition~\ref{prop:r-ward} (for $n\ge4$ both sides vanish by weight). The identity for $P^{\xi\eta}_0$ above now gives $J^\zeta_{(n)}Z=0$. Hence $Z$ is affine primary of conformal weight three. By (R1) and Lemma~\ref{lem:noprimaries}, $Z=0$.
\end{proof}

\begin{proof}[Proof of Theorem~\ref{thm:E}(2)]
By (R2), for every $q\ge2$ the vertex algebra $\W_q$ is generated by the $J^\xi$ and the $\tG^\xi$, $\xi\in\sli_2$. By (R1), Lemma~\ref{lem:r-prim}(1),(2) and Propositions~\ref{prop:r-ward} and~\ref{prop:r-zero},
\[
[J^\xi{}_\lambda J^\eta]=J^{[\xi,\eta]}-\lambda(\xi|\eta)\vac,\qquad [J^\xi{}_\lambda\tG^\eta]=\tG^{[\xi,\eta]},\qquad [\tG^\xi{}_\lambda\tG^\eta]=\sum_{n=0}^3\frac{\lambda^n}{n!}P^{\xi\eta}_n ,
\]
where the $P^{\xi\eta}_n$ are normally ordered polynomials in the $J^\zeta$ that do not depend on $q$. It is a standard fact that two simple vertex algebras generated by elements whose $\lambda$-brackets are given by the same normally ordered polynomials in these elements are isomorphic, via an isomorphism matching the generators. Hence $\W_q\cong\W_2$, via $J^\xi\mapsto J^\xi$ and $\tG^\xi\mapsto\tG^\xi$. The last assertion of Theorem~\ref{thm:E} follows from {\cite[Thm.~4.2]{AMPe}}.
\end{proof}

\section{The decomposition at the level \texorpdfstring{$k^{(1)}_{m,n}$}{k(1)}}\label{sec:decomp}

The notation of this section and of Appendix~\ref{app:F} is independent of that of Sections~\ref{sec:hook} and~\ref{sec:rect}: the symbols $j$, $\eta$, $E$, $P_a$, $N_b$, $M_{a,b}$, $T_\ell$ and $\tau$ are redefined below.

Let $k=k^{(1)}_{m,n}$, $n\ge2$, and let $j=(m+1)/(n-1)$ be a positive integer.
We write $\W=\W_k(\sli_{m+n},f_{m,n})$, $\mathfrak a=\sli_n\oplus\C H$ and
$\mathcal V=\mathcal V(\gn)$. With $N=m+n$ the normalisations of Section~\ref{sec:hook} give
\[
 k_1=k+m-1=-n+1/j,\qquad
 H=\frac mN J^{\{\varpi\}},\qquad [H_\lambda H]=\eta\lambda,\qquad
 \eta=-\frac{n}{m+1}.
\]
By \cite[Theorem~0.2.1]{GK}, $V^{k_1}(\sli_n)$ is simple. Thus
$\mathcal V=L_{k_1}(\sli_n)\otimes\Mh$, where $\Mh$ is the Heisenberg vertex algebra generated by $H$. We use the conformal vector for the Dynkin grading. It agrees with the Sugawara vector of $\mathcal V$ by \cite[Theorem~5.2]{AMP23}. We denote its modes by $L(r)$. For a dominant integral weight $\lambda$, put $c_\lambda=(\lambda|\lambda+2\rho)$, with $(\alpha|\alpha)=2$ for roots. On a copy of $V_\lambda$ annihilated by $t\mathfrak a[t]$ in $\W^{(\ell)}$, the eigenvalue of $L(0)$ is
\begin{equation}\label{eq:F-weight}
 h_{\lambda,\ell}=\tfrac j2 c_\lambda+\frac{\ell^2}{2\eta}.
\end{equation}
Put $d=(m+1)/2$, $E=\C^n$, $A_a=\operatorname{Sym}^a E$, and
$\lambda_{a,b}=a\omega_1+b\omega_{n-1}$. Then
\begin{equation}\label{eq:F-hab}
 h_{\lambda_{a,b},a-b}=d(a+b)+jab .
\end{equation}

\subsection{Products of the spaces generated by \texorpdfstring{$G^+$ and $G^-$}{G+ and G-}}
Let $X^\pm$ be the $\mathcal V$-submodules of $\W$ generated by
$\{G_i^\pm:1\le i\le n\}$. Their lowest spaces are $E$ and $E^*$, respectively, by Lemma~\ref{lem:gens} and \eqref{eq:lambda}. Both have conformal weight $d$ for the Dynkin grading. The generators of $\W$ in Lemma~\ref{lem:gens} with nonzero $H(0)$-eigenvalue are precisely the $G_i^\pm$. All the other generators have positive conformal weight. The spanning set of normally ordered products of their derivatives therefore gives
\begin{equation}\label{eq:F-lower}
 \W^{(\ell)}_h=0\quad(h<d|\ell|).
\end{equation}
At equality, for $\ell\ne0$, only products of $|\ell|$ undifferentiated $G_i^+$, or of $|\ell|$ undifferentiated $G_i^-$, occur.

For $\mathcal V$-submodules $B,C$ of $\W$ let $B*C$ be the span of all $u_{(r)}v$ with $u\in B$, $v\in C$, $r\in\Z$. The commutator formula gives stability under $\widehat{\mathfrak a}$ and hence under $\mathcal V$, including $L(-1)$. Skew-symmetry gives $B*C=C*B$ and $\mathcal V*B=B$. Also $(B*C)*D=B*(C*D)$. Indeed, on pairing with a homogeneous linear functional, the product and the iterate of the vertex operators give the two expansions of the same rational function. Such a functional therefore annihilates one of the two graded subspaces precisely when it annihilates the other.

Put $P_a=(X^+)^{*a}$, $N_b=(X^-)^{*b}$, $P_0=N_0=\mathcal V$ and $M_{a,b}=P_a*N_b$. By \eqref{eq:lambda} and Theorem~\ref{thm:B}, $\vac\in X^+*X^-$. Hence
\begin{equation}\label{eq:F-chain}
 M_{a,b}\subseteq M_{a+1,b+1},\qquad
 \W^{(\ell)}=\bigcup_{r\ge0}M_{\ell^++r,\ell^-+r}.
\end{equation}
For the second equality, the sum of the $M_{a,b}$ is closed under vertex products and contains the generators. Indeed, for $m>1$ the remaining generators of positive weight in the hook generating set are trivial $\mathfrak a$-modules. Their Sugawara Casimir eigenvalue is zero, so \cite[Theorem~3.2]{AMP23} excludes them from a minimal set of generators in the simple quotient. For $m=1$, the weight-one space is $\sli_{n+1}=\mathfrak a\oplus E\oplus E^*$. In particular $P_a$ and $N_a$ are nonzero for every $a$, since $P_a*N_a$ contains $\vac$.

Write $\mathfrak u_-=t^{-1}\mathfrak a[t^{-1}]$ and $\mathfrak u_+=t\mathfrak a[t]$. For a graded $\widehat{\mathfrak a}$-module $B$ put $Q(B)=B/\mathfrak u_-B$. Suppose $B,C$ are generated by homogeneous finite-dimensional $\mathfrak a$-modules $U,V$, respectively, annihilated by $\mathfrak u_+$. The coefficients of $Y(u,z)v$, $u\in U$, $v\in V$, generate $B*C$ as a $\widehat{\mathfrak a}$-module. To see this, for $x\in\mathfrak a$ first use
\[
 [x(p),Y(u,z)]=z^pY(x(0)u,z),\qquad u\in U,\quad p\in\Z,
\]
to commute each negative mode on the second argument to the left. For the first argument use, for $r\ge1$,
\[
 Y(x(-r)w,z)=\frac{1}{(r-1)!}\no{\partial_z^{\,r-1}Y(x,z)Y(w,z)} .
\]
In this normal product the negative modes act on the output and the nonnegative modes act on the second argument. Induction on the number of negative modes in the first argument now proves the assertion. The span of the top coefficients themselves is stable under the zero and positive modes by the same commutator formula. Consequently $Q(B*C)$ is spanned by their images. In each degree these are the image of a single $\sli_n$-homomorphism from $U\otimes V$. Modulo $\mathfrak u_-$ the Sugawara operator $L(0)$ acts by the zero-mode Casimir and the term $H(0)^2/(2\eta)$. Thus a given $V_\lambda$ in $Q(B*C)$ can occur only in the degree \eqref{eq:F-weight}, with multiplicity at most its multiplicity in $U\otimes V$.

\begin{lemma}\label{lem:F-pure}
The spaces $P_a,N_b$ are generated by their lowest spaces $A_a,A_b^*$, of weights $ad,bd$, respectively. These are also the full spaces $\W^{(a)}_{ad}$ and $\W^{(-b)}_{bd}$. The $(-1)$-products on the lowest spaces give surjections $A_a\otimes A_b\to A_{a+b}$ and $A_a^*\otimes A_b^*\to A_{a+b}^*$.
\end{lemma}
\begin{proof}
For $a\ge2$ apply the preceding observation to $P_{a-1}*X^+$, assuming the assertion for $P_{a-1}$. The two possible highest weights in $A_{a-1}\otimes E$ are $a\omega_1$ and $a\omega_1-\alpha_1$. The first has conformal weight $ad$. The second has weight $ad-ja$, excluded by \eqref{eq:F-lower}. The nonzero, lower bounded module $P_a$ has nonzero $Q(P_a)$, and lifts of this quotient generate $P_a$ by induction on conformal weight. Its lowest space is therefore $A_a$. The argument for $N_b$ uses $\omega_{n-1}$ and $\alpha_{n-1}$. Equality with the full lowest spaces follows from the description after \eqref{eq:F-lower}. Finally $P_a*P_b=P_{a+b}$, and the map on $Q(P_{a+b})=A_{a+b}$ is given by the $(-1)$-product by conformal weight. The same argument applies to $N_a*N_b$.
\end{proof}

\subsection{Highest weight spaces in \texorpdfstring{$\W^{(\ell)}$}{W(l)}}
Let $T_\ell=(\W^{(\ell)})^{\mathfrak u_+}$ and $Q_\ell=Q(\W^{(\ell)})$. The finite-dimensional decomposition is
\begin{equation}\label{eq:F-mixed}
 A_a\otimes A_b^*=\bigoplus_{s=0}^{\min(a,b)}V_{\lambda_{a-s,b-s}} .
\end{equation}
Indeed contraction pairs the two symmetric powers, and the kernel of contraction onto bidegree $(a-1,b-1)$ is the Cartan component. This also gives \eqref{eq:F-mixed} for $n=2$. By \eqref{eq:F-chain} the images of $Q(M_{a,b})$ in $Q_\ell$ for $a-b=\ell$ are increasing. The observation preceding Lemma~\ref{lem:F-pure} shows that only the types in \eqref{eq:F-mixed} can occur in each image, with multiplicity at most one. The same bound holds in $Q_\ell$.

\begin{proposition}\label{prop:F-prim}
The projection $T_\ell\longrightarrow Q_\ell$ is an isomorphism. Each irreducible $\sli_n$-submodule of $T_\ell$ generates an irreducible $\mathcal V$-submodule of $\W$.
\end{proposition}
\begin{proof}
We first show that $M_{a,b}$ is generated by vectors annihilated by $\mathfrak u_+$. Consider $Y(u,z)v$ on $A_a\otimes A_b^*$, as a Laurent series with coefficients in $M_{a,b}$. For $x\in\mathfrak a$ and $r>0$ it satisfies
\begin{equation}\label{eq:F-Ward}
 x(r)Y(u,z)v=z^rY(x(0)u,z)v .
\end{equation}
Its first nonzero coefficient takes values in $M_{a,b}^{\mathfrak u_+}$, is $\sli_n$-equivariant, and is homogeneous. By \eqref{eq:F-weight} and \eqref{eq:F-hab} the types in \eqref{eq:F-mixed} have distinct conformal weights. Hence this coefficient is a projection onto a single $V_\mu$ followed by an embedding into $M_{a,b}$. That embedding extends to a homomorphism from the module induced from $V_\mu$ at level $k_1$, tensored with $\mathcal F_{a-b}$.

For the same projection, Proposition~\ref{prop:series} gives a series in this induced module with prescribed first coefficient, satisfying \eqref{eq:F-Ward}. Its power of $z$ on the lowest space is $h_{\mu,a-b}-d(a+b)$. Subtract its image from $Y(u,z)v$. The difference satisfies \eqref{eq:F-Ward} and the zero-mode identities, and starts in strictly higher conformal weight if it is nonzero. Its first coefficient must again have one of the finitely many weights in \eqref{eq:F-mixed}. Repetition expresses $Y(u,z)v$ exactly as the sum of the images of the prescribed series. Thus the generating coefficients of $M_{a,b}$ belong to the submodules generated by these copies of $V_\mu$. Equation~\eqref{eq:F-chain} now gives the surjection $T_\ell\to Q_\ell$.

For the Dynkin conformal vector, $\W_0=\C\vac$ and $L(1)\W_1=0$, since all the generators of weight one are primary, including the $G_i^\pm$ when $m=1$. The restricted dual action is given by transposing $Y(e^{zL(1)}e^{\pi iL(0)}z^{-2L(0)}u,z^{-1})$ for the half-integral grading \cite[Sec.~2.1, Remarks~2.5 and~2.8]{BG}. The functional equal to $1$ on $\vac$ and zero on the positive weight spaces is annihilated by $L(-1)$ since $L(1)\W_1=0$. It therefore defines a homomorphism from $\W$ to its restricted dual taking $\vac$ to this functional. Simplicity and equality of the graded dimensions give a nondegenerate invariant bilinear form $(\, ,\,)_{\W}$. For $x\in\mathfrak a$ the adjoints of $L(0)$ and $x(r)$ are $L(0)$ and $-x(-r)$, respectively. It follows in each conformal weight $h$ that
\[
 (T_\ell)_h\simeq (Q_{-\ell})_h^* .
\]
The surjections for $\ell$ and $-\ell$ now imply equality of dimensions in each degree, so $T_\ell\to Q_\ell$ is injective as well.

Let $V_\mu\subset T_\ell$ generate a cyclic module $S$. Any proper nonzero submodule of $S$ is graded since it is stable under $L(0)$. Its lowest conformal weight must exceed $h_{\mu,\ell}$ because $V_\mu$ is irreducible and generates $S$. Its lowest space would lie in both $T_\ell$ and $\mathfrak u_-\W^{(\ell)}$, by the spanning set of negative modes on $V_\mu$. Their intersection is zero. This proves the second assertion.
\end{proof}

\begin{proof}[Proof of Theorem~\ref{thm:F}]
By Proposition~\ref{prop:F-prim}, $\W^{(\ell)}$ is generated by irreducible submodules of the asserted types, each occurring at most once. Their sum is direct since a simple module contained in a finite direct sum of simple modules maps nontrivially to an isomorphic summand. It remains to prove that $V_{\lambda_{a,b}}$ occurs for every $a,b>0$. The cases with $ab=0$ follow from Lemma~\ref{lem:F-pure}.

Let $F(z)$ be the four-linear form with matrix coefficient
\begin{equation}\label{eq:F-four}
 \bigl(Y(v,1)Y(u,z)w,t\bigr)_{\W},
 \qquad w\in A_b^*,\quad u\in A_a,\quad v\in A_b,\quad t\in A_a^* .
\end{equation}
This form is $\sli_n$-invariant, and all four lowest spaces are primary for the Sugawara vector. The identity
\[
 L(-1)u=j\sum_i x_i(-1)x^i(0)u+\frac a\eta H(-1)u
\]
for dual bases of $\sli_n$, together with the commutator formula for $x(r)$ and $H(r)$, gives the Knizhnik--Zamolodchikov equation \cite{KZ}
\begin{equation}\label{eq:F-ODE}
 \frac{dF}{dz}=F(z)\left(\frac{j\Omega_{12}-ab/\eta}{z}
                          +\frac{j\Omega_{23}+ab/\eta}{z-1}\right).
\end{equation}
Here $w,u,v,t$ are the factors at $0,z,1,\infty$, in this order, and $\Omega_{ij}$ acts by $\sum_s x_s^{(i)}(x^s)^{(j)}$. Dividing $F$ by $z^{-ab/\eta}(1-z)^{ab/\eta}$ removes the scalar terms. We take real logarithms on $0<z<1$.

At $z=1$ the product of $u$ and $v$ has no negative powers of $1-z$, by \eqref{eq:F-lower}. Its constant coefficients span $A_{a+b}$ as $u,v$ vary, by Lemma~\ref{lem:F-pure}. The constant coefficient of \eqref{eq:F-four} is nonzero as a four-linear form. Indeed, for $s\in A_{a+b}$ the functional $(Y(s,1)w,t)_{\W}$ is a nonzero scalar multiple of $(s,w_{(-1)}t)_{\W}$. Indeed, skew-symmetry gives $(Y(w,-1)s,t)_{\W}$ since $L(1)t=0$. Moving $Y(w,-1)$ to the other variable by invariance, and using $L(1)w=0$, leaves just $w_{(-1)}t$ in weight $(a+b)d$. The $w_{(-1)}t$ span $A_{a+b}^*$ and the pairing between the opposite lowest spaces is nondegenerate.

By the finite-dimensional Pieri rule, the summands of $A_a\otimes A_b$ correspond to the partitions $(a+b-r,r)$, $0\le r\le\min(a,b)$. The exponents of the full equation at $1$ are $-jr(a+b+1-r)$, by the Casimir formula. Thus $A_{a+b}$ has exponent zero and all the others have distinct negative exponents. Lemma~\ref{lem:regular} gives an independent basis of solutions with these first exponents and prescribed first coefficients. It follows that \eqref{eq:F-four} lies on the line for $A_{a+b}$ at $1$.

At $0$ the expansion in the proof of Proposition~\ref{prop:F-prim} shows that only the lines associated with the $V_\mu$ actually obtained in $M_{a,b}$ can contribute. In detail, after applying the homomorphism from the induced module, the matrix coefficient of each prescribed series is determined by its restriction to $V_\mu\otimes A_b\otimes A_a^*$. Moving $x(-r)$ to the insertion at $1$ gives the Ward identity \eqref{eq:wardtest} of the appendix. That identity identifies this matrix coefficient with the specialised normalised solution for $V_\mu$, up to the common Heisenberg factor. In particular the choice of solution at a resonant exponent is fixed.

By Proposition~\ref{prop:F-overlap}, the projection of the line for $A_{a+b}$ at $1$ onto the line for $V_{\lambda_{a,b}}$ at $0$ is nonzero. Consequently $V_{\lambda_{a,b}}$ occurs in $M_{a,b}$. Equations~\eqref{eq:F-chain} and~\eqref{eq:F-mixed} and Proposition~\ref{prop:F-prim} give the decomposition asserted in Theorem~\ref{thm:F}.
\end{proof}

In particular, if $u_a\in A_a$ and $w_b\in A_b^*$ are highest weight vectors, the projection of $(u_a)_{(-jab-1)}w_b$ onto the summand with highest weight $\lambda_{a,b}$ is nonzero. Indeed its first coefficient is the Cartan projection in \eqref{eq:F-mixed}, and its exponent is $jab$ by \eqref{eq:F-hab}.

\begin{remark}
For $n=2$ the summands in $\W^{(\ell)}$ have highest weights $(|\ell|+2s)\omega_1$, $s\ge0$, in agreement with \cite{ACGY}. When $(m+1)/(n-1)$ is not an integer, $\W^{(0)}=\mathcal V$ by \cite[Theorem~8.2]{AMP23}. For $m=1$ and $n\in\{2,3\}$ the decomposition of Theorem~\ref{thm:F} was also checked by computer in low conformal weights.
\end{remark}

\appendix
\section{The Knizhnik--Zamolodchikov equation at a positive integral parameter}\label{app:F}

Throughout the appendix $\mathfrak g=\sli_n$, $(x|y)=\tr(xy)$, and
$\Omega=\sum_i x_i\otimes x^i$ for dual bases of $\mathfrak g$. On the
$V_\mu$-isotypic component of $U\otimes V$, where $U,V$ are irreducible finite-dimensional $\mathfrak g$-modules, $\Omega$ acts by
$\gamma_\mu=(c_\mu-c_U-c_V)/2$. All finite-dimensional representations below are over $\C$.

\subsection{Dependence on the parameter}
For finite-dimensional $\mathfrak g$-modules at distinct points $z_i$, the Knizhnik--Zamolodchikov connection has equation
\begin{equation}\label{eq:kz-flat}
 dF=\tau\sum_{i<l}\Omega_{il}\,d\log(z_i-z_l)\,F .
\end{equation}
On functionals we use the transposed residues. These are the Casimir operators on the dual tensor factors. At a collision, write $z$ for the difference of the two coordinates, keeping the remaining points fixed. The equation in this variable has the form $F'=\tau(A/z+B(z))F$, with $B$ holomorphic and $A$ diagonalisable. Fix a branch of $\log z$. For generic $\tau$, the normalised fundamental matrix is $\Phi(z,\tau)z^{\tau A}$ with $\Phi(0,\tau)=1$. In particular this normalisation specifies the solution with leading term $z^{\tau\gamma}v$ for every $v$ in the $\gamma$-eigenspace of $A$.

\begin{lemma}\label{lem:regular}
Suppose that every module in \eqref{eq:kz-flat} is a finite direct sum of irreducible finite-dimensional $\mathfrak g$-modules. Let $A$ and $\Phi(z,\tau)$ be as above, for the collision of two of the points, and let $j\in\Z_{>0}$. Then every coefficient of the power series $\Phi(z,\tau)$ is holomorphic in $\tau$ at $\tau=j$, and the series converges for $|z|$ small, uniformly for $\tau$ near $j$. On a sufficiently small punctured sector, $\Phi(z,j)z^{jA}$ is a fundamental matrix of the equation at $\tau=j$. The normalised matrix remains holomorphic in $\tau$ and invertible at $\tau=j$ after continuation along a fixed path avoiding the singularities.
\end{lemma}
\begin{proof}
Assume first that all factors are irreducible. We claim that the monodromy of \eqref{eq:kz-flat} on each pure braid at $\tau=j$ is scalar. On $E^{\otimes D}$, $E=\C^n$, one has $\Omega_{il}=P_{il}-1/n$ with $P_{il}$ the permutation of the two tensor factors. Replacing $\Omega_{il}$ by $P_{il}+1$ changes the system by a scalar factor. For the latter system \cite[Theorem~1.1]{FV} gives a polynomial basis of solutions on each irreducible $\mathfrak S_D$-module at every positive integer $j$. Its pure monodromy is the identity. For arbitrary irreducible factors write each as a summand of a tensor power of $E$. In particular $E^*\simeq\bigwedge^{n-1}E$. Replace the point $z_i$ by distinct points $z_i+\epsilon c_{i,r}$, one for each factor in that power. Along any fixed pure loop of the $z_i$, the internal differences are constant and the intergroup connection forms converge uniformly, on each smooth piece of the loop, to
\[
 j\sum_{i<l}\sum_{r,s}\Omega_{(i,r),(l,s)}\,d\log(z_i-z_l).
\]
The monodromy of each split loop is scalar. Continuous dependence of parallel transport gives the same assertion in the limit. The inner sum is precisely the Casimir for the diagonal actions on the two tensor powers. Restriction to the chosen summands proves the assertion. Direct sums can be treated one summand at a time.

In particular the local monodromy at the collision is scalar on a product of irreducible factors. After multiplication by one scalar power of $z$, every solution at $\tau=j$ is single-valued and meromorphic at zero, by the regular singularity. Filter this solution space by order at zero. A leading coefficient of exponent $j\gamma$ lies in the $\gamma$-eigenspace of $A$, and the leading-coefficient map on each graded piece is injective. The dimensions of all the graded pieces add up to the dimension of the full system, as do the dimensions of the eigenspaces of $A$. Each leading-coefficient map is therefore onto. Choosing a basis with prescribed leading coefficients gives a fundamental matrix $G(z)z^{jA}$ with $G$ holomorphic and $G(0)=1$.

In the substitution $F=G(z)Z$ the equation becomes
\[
 Z'=\left(\frac{\tau A}{z}+(\tau-j)C(z)\right)Z,\qquad
 C(z)=j^{-1}G(z)^{-1}G'(z).
\]
Set $Z=K(z,\tau)z^{\tau A}$ and $K=\sum_{p\ge0}K_pz^p$, $K_0=1$.
If $C(z)=\sum_{r\ge0}C_rz^r$, then
\begin{equation}\label{eq:kz-reg-rec}
 (p-\tau\ad(A))K_p=(\tau-j)\sum_{r=0}^{p-1}C_rK_{p-1-r}\qquad(p>0).
\end{equation}
On an eigenspace of $\ad(A)$ of eigenvalue $\delta$ with $p=j\delta$, the scalar $(\tau-j)/(p-\tau\delta)$ equals $-1/\delta$. On the other eigenspaces the denominator is nonzero near $j$. Induction gives holomorphy of every $K_p$. For $\tau$ in a fixed small disc about $j$ the inverses in \eqref{eq:kz-reg-rec} are $O(p^{-1})$ for all sufficiently large $p$. Since the coefficients $C_r$ are geometrically bounded, the recursion is majorised by a convergent power series on a smaller disc in $z$, uniformly in $\tau$. The product $GK$ is the generic normalised $\Phi$ and has constant term $1$ also at $j$. Ordinary continuation of a fundamental matrix proves the last assertion.
\end{proof}

\subsection{Series with a prescribed lowest coefficient}
For a level $\kappa$ write $D_\kappa(\mu)$ for the module induced from $V_\mu$ with $t\mathfrak g[t]$ acting trivially. As a graded vector space it is
$U(t^{-1}\mathfrak g[t^{-1}])\otimes V_\mu$, with $V_\mu$ in degree zero. Put $\tau=(\kappa+n)^{-1}$.

\begin{proposition}\label{prop:series}
For each $\mathfrak g$-map $p_\mu:U\otimes V\to V_\mu$ there is a series
\begin{equation}\label{eq:kz-induced}
 I_\mu(z)=z^{\tau\gamma_\mu}\sum_{s\ge0}f_s z^s,\qquad f_0=p_\mu,\qquad
 f_s:U\otimes V\longrightarrow D_\kappa(\mu)[s],
\end{equation}
whose coefficients are rational in $\tau$ and regular at all $j\in\Z_{>0}$. The maps $f_s$ commute with the action of $\mathfrak g$ and satisfy
$x(r)f_s(u,v)=f_{s-r}(xu,v)$ for $r>0$, where $f_t=0$ for $t<0$. At a positive integer $j$ their matrix coefficients against finite-dimensional insertions, as in \eqref{eq:wardtest} below, are the values of the generic normalised solutions of \eqref{eq:kz-flat}.
\end{proposition}
\begin{proof}
Over $\C(\tau)$ the natural affine contragredient pairing between $D_\kappa(\mu)$ and the module induced from $V_\mu^*$ is nonsingular in each degree. Indeed, it is determined by the evaluation on the lowest spaces and $x(r)^*=-x(-r)$. In each of two ordered monomial bases rescale each negative mode by $\kappa^{-1/2}$. As $\kappa\to\infty$ the commutators of these rescaled modes with the opposite modes contribute only their central contractions $\pm r(x|y)$ in the limit. Moving the modes through a fixed monomial gives the usual nonsingular pairing of symmetric powers of the spaces $\mathfrak g t^{-r}$, $r\ge1$, tensored with the evaluation of the lowest spaces. The Gram determinant is thus nonzero over $\C(\tau)$.

Define $f_s$ first through this pairing by
\[
 (f_s(u,v),x(-r)w)=-(f_{s-r}(xu,v),w)\qquad(r>0).
\]
This prescription respects the relations in $U(t^{-1}\mathfrak g[t^{-1}])$, since reversing two factors and taking their difference acts on $u$ by the negative of their bracket. Equivariance under $\mathfrak g$ follows from that of $p_\mu$. Nonsingularity gives the maps in \eqref{eq:kz-induced} and the asserted relations with the positive modes. The Sugawara expression for $L(0)$ on degree $s$, after subtracting the conformal weights of $U,V$, gives
\begin{equation}\label{eq:kz-induced-rec}
 f_s(s+\tau\gamma_\mu-\tau\Omega)
 =\tau\sum_{r=1}^s\sum_i x_i(-r)\, f_{s-r}(x^i\otimes1).
\end{equation}
In this formula $f_{s-r}(x^i\otimes1)$ denotes composition with the action on $U$. The right action of $\Omega$ comes from the zero-mode Casimir on $U\otimes V$. For $s>0$ the operator on the left is generically invertible, so the coefficients are rational in $\tau$ and uniquely specified.

To examine their possible poles, choose distinct points $w_i\ne0$ and finite-dimensional modules $B_i$ at those points, with one further module $B_\infty$ at infinity. Extend any invariant functional $l$ on $V_\mu\otimes\bigotimes_i B_i\otimes B_\infty$ to the induced module by
\begin{equation}\label{eq:wardtest}
 l(x(-r)y;\mathbf b)=-\sum_i w_i^{-r}\,l(y;x^{(i)}\mathbf b),\qquad r>0 .
\end{equation}
The assignment $x(-r)\mapsto\sum_i w_i^{-r}x^{(i)}$ respects brackets. The minus sign and reversal of products in \eqref{eq:wardtest} then give a well-defined functional. Inserting \eqref{eq:wardtest} into \eqref{eq:kz-induced-rec} and using
$(z-w_i)^{-1}=-\sum_{r\ge1}z^{r-1}w_i^{-r}$ gives precisely the equation in $z$ with residues $\tau\Omega_{UV}$ at $0$ and $\tau\Omega_{U B_i}$ at $w_i$. The leading coefficient is $l\circ(p_\mu\otimes1)$. For generic $\tau$ the tested series is the normalised solution with this coefficient, including the zero solution when the coefficient vanishes. By Lemma~\ref{lem:regular} each tested coefficient is regular at $j$.

These tests separate the degree-$s$ space of the induced module. For $s\ge1$ take at least $s$ distinct nonzero $w_i$. The matrix $(w_i^{-r})_{i,1\le r\le s}$ has rank $s$. Evaluation at the $w_i^{-1}$ is therefore injective on the linear span of the $x(-r)$ with $1\le r\le s$. In the filtration by the number of factors, its associated graded map on the leading part of any element of degree $s$ is the symmetric power of this injection. Hence evaluation into $U(\mathfrak g^{\oplus t})$, $t=\#\{w_i\}$, is injective on this homogeneous space. The reversal with signs in \eqref{eq:wardtest} is the enveloping algebra antipode and preserves injectivity. Finite-dimensional representations separate the elements of $U(\mathfrak g^{\oplus t})$. Indeed its action by invariant differential operators on $\C[\mathrm{SL}_n^t]$ is faithful, as seen from the principal symbol at the identity, and every regular function lies in a finite-dimensional translation module. Such modules are sums of outer tensor products. Taking $B_\infty=(V_\mu\otimes\bigotimes_iB_i)^*$ and the evaluation functional permits arbitrary matrix entries, also on $V_\mu$. If $f_s$ had a pole, a test detecting its leading polar coefficient would retain that pole. This proves the proposition.
\end{proof}

For the additional Heisenberg vertex algebra used in Section~\ref{sec:decomp}, with $[H_\lambda H]=\eta\lambda$, multiply \eqref{eq:kz-induced} by
\begin{equation}\label{eq:F-fock}
 z^{pq/\eta}
 \exp\left(\frac p\eta\sum_{r\ge1}\frac{H(-r)}{r}z^r\right)|p+q\rangle .
\end{equation}
Here $p,q$ are the $H(0)$-eigenvalues on the two lowest spaces and $|p+q\rangle$ generates $\mathcal F_{p+q}$. Commuting $H(r)$ through the exponential gives \eqref{eq:F-Ward}. Formula~\eqref{eq:wardtest} then gives precisely the scalar factors of the four-point equation in Section~\ref{sec:decomp}.

\subsection{A coefficient of the four-point equation}
Take $a,b>0$. Consider the $\sli_n$ equation \eqref{eq:kz-flat} on the invariant four-linear forms with factors $A_b^*,A_a,A_b,A_a^*$ at $0,z,1,\infty$, respectively. On $0<z<1$ use real logarithms of $z$ and $1-z$. At each endpoint the tensor product of the two colliding factors and that of the complementary pair are multiplicity-free and dual to each other. Each intermediate summand thus determines a line of solutions by the normalisation of Lemma~\ref{lem:regular}. At $z=1/2$ let $\Pi_\lambda^0$ be the projection onto the line for $\lambda=\lambda_{a,b}$ at $0$ along the other lines at $0$. Let $\Pi_C^1$ be the corresponding projection for $C=A_{a+b}$ at $1$ along the other lines at $1$.

\begin{proposition}\label{prop:F-overlap}
At $\tau=j\in\Z_{>0}$ one has
\begin{equation}\label{eq:F-trace}
 \tr(\Pi_\lambda^0\Pi_C^1)
   =\frac{\dim V_{\lambda_{a,b}}}{\dim A_{a+b}}\binom{a+b}{a}^{-2}.
\end{equation}
In particular the projection of the line for $C$ at $1$ onto the line for $V_\lambda$ at $0$ is nonzero.
\end{proposition}
\begin{proof}
Write $\Xi(\tau)=\tr(\Pi_\lambda^0(\tau)\Pi_C^1(\tau))$. The normalised solutions at both collisions are holomorphic and independent near $0$ in the parameter $\tau$ and, by Lemma~\ref{lem:regular}, near $j$. They are meromorphic in $\tau$ after continuation to $z=1/2$. Indeed the Frobenius recursion has denominators $p-\tau\delta$ for differences $\delta$ of residue eigenvalues, and on each compact parameter set only finitely many $p$ can give a pole. Continuation in $z$ on a fixed subinterval introduces no further poles.

For generic $\tau$ the eigenvalues of local monodromy distinguish the intermediate summands at each collision. At $1$ the residue eigenvalues differ from the value on $C$ by $-r(a+b+1-r)$. At $0$ they differ from the value on $V_\lambda$ by $-r(a+b+n-1-r)$. These lists are strictly decreasing for $0\le r\le\min(a,b)$. The two projections are therefore the spectral projections of the pure braids encircling $0$ and $1$, with basepoint $1/2$ and paths along the real interval.

We use the Drinfel'd--Kohno monodromy theorem \cite[Corollary~4.4]{EtK} and quantum Schur--Weyl duality \cite{Ji} to compute the trace of these two spectral projections. We give the specialisation explicitly since the monodromy eigenvalues coincide at $\tau=j$. Set $q=\exp(\pi i\tau)$, $u=q^2$, and use the type $A$ Hecke algebra with relation $(T_i-u)(T_i+1)=0$. Indeed the interchange on $E\otimes E$ has eigenvalues $q$ and $-q^{-1}$ up to a common scalar. Its Hecke normalisation has eigenvalues $u$ and $-1$. The monodromy theorem is stated in \cite{EtK} for a formal parameter and for the tensor powers of one module. We apply it to the direct sum of the three modules at $0,z,1$, restrict to the relevant summand of the tensor cube and to the pure braid group, and regard $\tau$ as a formal parameter at $\tau=0$. It then identifies the two pure braids simultaneously with the double interchanges of the first two and of the middle two factors in the corresponding $U_q(\sli_n)$-modules. On a fixed intermediate summand their eigenvalue is $\exp(2\pi i\tau\gamma_\mu)$ with $\gamma_\mu$ for the two factors concerned. Common scalar factors have no effect on their spectral projections. Both projections are holomorphic at $\tau=0$, so the resulting identity between the Taylor expansions at $\tau=0$ is an identity of functions near $\tau=0$. For the invariant functionals the residue matrices are transposed. In standard tensor bases for $E,E^*$ the Casimir matrices are real symmetric, so the same calculation applies to their restrictions in an orthonormal real basis of the invariant space.

Realise the four factors by the diagrams
\[
 (b^{n-1}),\quad (a),\quad (b),\quad (a^{n-1})
\]
in the tensor power of $E$ of degree $D=n(a+b)$. The notation $(b^{n-1})$ means $n-1$ rows of length $b$. The invariant multiplicity space comes from the rectangle $R=((a+b)^n)$, which affords the determinant power for $\gl_n$. Let $e$ be the product of primitive Young idempotents for the four diagrams in their respective blocks of strands. In the Hecke algebra of the first two blocks together let $z_{12}$ be the central idempotent for $(a+b,b^{n-2})$, the lift of $\lambda$. In that of the middle two blocks let $z_{23}$ be the central idempotent for the row $(a+b)$. Each commutes with $e$. By Schur--Weyl duality the two pair projections on the invariant multiplicity space are precisely the restrictions of $z_{12}$ and $z_{23}$ to the image of $e$ in the simple Hecke module of shape $R$, since restriction to each pair of blocks selects its indicated intermediate diagram. Thus $\Xi(\tau)$ is the trace of $e z_{12}z_{23}$ in that module.

All these idempotents can be taken over the rational functions in $u$ regular at $u=1$, with their ordinary Young idempotents as specialisations \cite{Gy}. To see the same regularity directly for the trace, take a primitive idempotent $e_R$ of shape $R$ and use the left ideal $\mathsf H_D(u)e_R$. Its trace in question is the trace of left multiplication by $e z_{12}z_{23}$ followed by right multiplication by $e_R$ on the full Hecke algebra. Right multiplication is a projection and commutes with the left action. In the standard basis this trace is therefore a rational function $R_0(u)$ regular at $1$. We have proved $\Xi(\tau)=R_0(e^{2\pi i\tau})$ for $\tau$ near zero, hence as an identity of meromorphic functions. Since $e^{2\pi ij}=1$, the two holomorphic values are equal. 

It remains to compute the value at $\tau=0$. The solutions are constant and both decompositions are orthogonal for the Hermitian forms induced from the standard form on $E$. Under the identification with invariant endomorphisms, the line for $C$ corresponds to the orthogonal projector $P_C$ on $A_a\otimes A_b$ and the line for $V_\lambda$ to the orthogonal projector $P_\lambda$ on $A_a\otimes A_b^*$. Regrouping the four indices sends $P_C$ to its partial transpose in the $b$ indices, denoted by $P_C^{\Gamma_b}$, and preserves the Hilbert--Schmidt norm. This endomorphism commutes with $\sli_n$ on $A_a\otimes A_b^*$. Its scalar on the Cartan component is its matrix entry on the unit highest weight vector $e_1^{\otimes a}\otimes(e_n^*)^{\otimes b}$. By partial transpose this is the diagonal entry of $P_C$ on $e_1^{\otimes a}\otimes e_n^{\otimes b}$. The full symmetriser defining $P_C$ has precisely $a!b!$ permutations fixing this word among the $(a+b)!$ permutations. The scalar is therefore $\binom{a+b}{a}^{-1}$. It follows that
\[
 \big\langle P_\lambda,P_C^{\Gamma_b}\big\rangle_{\rm HS}
   =\dim V_\lambda\,\binom{a+b}{a}^{-1},\qquad
 \|P_\lambda\|_{\rm HS}^2=\dim V_\lambda,\qquad
 \|P_C\|_{\rm HS}^2=\dim C .
\]
The trace of the product of the two orthogonal line projections is the squared absolute inner product of their unit vectors. This proves \eqref{eq:F-trace}.
\end{proof}

 \subsection*{AI disclosure} The authors acknowledge the use of OpenAI's ChatGPT and Anthropic's Claude  as an auxiliary tool during
the preparation of this manuscript, including for mathematical discussion and editorial
assistance. The authors take full responsibility for the final manuscript.
 
\subsection*{Funding information} This paper arose from research meetings in Zagreb and in Rome funded by Croatian Science Foundation
grant IP-2022-10-9066.\par
D.A. was partially supported by the Croatian Science Foundation under the project
IP-2022-10-9006 and by the project ``Implementation of cutting-edge research and its
application as part of the Scientific Center of Excellence for Quantum and Complex
Systems, and Representations of Lie Algebras'', Grant No.\ PK.1.1.10.0004, co-financed
by the European Union through the European Regional Development Fund - Competitiveness and Cohesion Program 2021-2027.\par
P.MF and P.P. are partially supported by the PRIN project 2022S8SSW2 - Algebraic
and geometric aspects of Lie theory - CUP B53D23009420006, a project cofinanced by
European Union - Next Generation EU fund.\par
P.P. is partially supported by GNSAGA.

\end{document}